\documentclass[USenglish]{article}

\usepackage[utf8]{inputenc}
\usepackage[big,online]{dgruyter-ppn}
\usepackage{lmodern} 
\usepackage{microtype}
\usepackage[numbers,square,sort&compress]{natbib}
\usepackage{color}
\usepackage{calrsfs}
\RequirePackage{silence}
\theoremstyle{dgthm}
\newtheorem{theorem}{Theorem}
\newtheorem{corollary}{Corollary}
\newtheorem{proposition}{Proposition}
\newtheorem{lemma}{Lemma}

\theoremstyle{dgdef}

\newtheorem{remark}{Remark}

\newcommand{\R}{{\mathbb R}}
\renewcommand{\S}{{\mathbb S}}
\newcommand{\N}{{\mathbb N}}

\newcommand{\be}[1]{\begin{equation}\label{#1}}
\newcommand{\ee}{\end{equation}}
\renewcommand{\(}{\left(}
\renewcommand{\)}{\right)}
\newcommand{\ird}[1]{\int_{\R^d}{#1}\,dx}
\newcommand{\isd}[1]{\int_{\S^d}{#1}\,d\sigma}
\newcommand{\irdmu}[1]{\int_{\R^d}{#1}\,d\mu}
\newcommand{\isn}[1]{\int_{\S^d}{#1}\,d\sigma_n}
\newcommand{\isns}[1]{\kern-2pt\int_{\S^d}{\kern-4pt #1}\,d\sigma_n}

\newcommand{\nrmS}[2]{\|{#1}\|_{\mathrm L^{#2}(\S^d)}}
\newcommand{\nrmSn}[2]{\|{#1}\|_{\mathrm L^{#2}(\S^d,d\sigma_n)}}

\newcommand{\DD}{\mathsf D_\alpha}
\newcommand{\DDD}{\nabla_{\!\alpha}}
\newcommand{\LL}{\mathsf L_{\alpha,n}}
\newcommand{\LLL}{\mathsf L_{\alpha,n}}
\newcommand{\scA}{\mathrm a}
\newcommand{\scB}{\mathrm b}
\newcommand{\scC}{\mathrm c}

\begin{document}

\title{Parabolic carr\'e du champ estimates and symmetry results for weighted interpolation inequalities on the sphere}
\runningtitle{Symmetry results using nonlinear parabolic flows}

\date{December 27, 2026}

\author[1]{Esther Bou Dagher}
\author*[2]{Jean Dolbeault}
\runningauthor{E.~Bou Dagher and J.~Dolbeault}
\affil[1]{\protect\raggedright 
CEREMADE (CNRS UMR n$^\circ$ 7534), PSL University, Universit\'e Paris-Dauphine, Place de Lattre de Tassigny, 75775 Paris 16, France, e-mail: esther.bou-dagher@dauphine.psl.eu}
\affil[2]{\protect\raggedright 
CEREMADE (CNRS UMR n$^\circ$ 7534), PSL University, Universit\'e Paris-Dauphine, Place de Lattre de Tassigny, 75775 Paris 16, France, e-mail: dolbeaul@ceremade.dauphine.fr}
	
\abstract{We study the phase transition between symmetry and symmetry breaking for the optimal functions in Gagliardo-Nirenberg-Sobolev (GNS) and critical Caffarelli-Kohn-Nirenberg (CKN) inequalities rewritten on the sphere. Our main tool is a generalized \emph{carré du champ} technique adapted to nonlinear parabolic flows. We use the \emph{pressure} variable, which provides elegant expressions. In the case of (CKN), this justifies a key parabolic computation, which was known only at formal level.}


\date{December 28, 2026}

\maketitle
	
\section{Introduction}\label{Sec:Intro}
In this paper, we consider three families of inequalities.
\\[4pt]
(i) \emph{Gagliardo-Nirenberg-Sobolev inequalities on $\S^d$.} If $d\sigma$ denotes the uniform probability measure on the unit sphere $\S^d$, then for any $p\in(2,+\infty)$ if $d=1$ or $2$ and $p\in(2,2^*]$ with $2^*=2\,d/(d-2)$ if $d\ge3$, any $\theta\ge\theta_\star:=d\,(p-2)/(2\,p)$, any $\lambda>0$ and any $u\in\mathrm H^1(\S^d,d\sigma)$, we have
\be{Ineq:GNS}
\(\nrmS{\nabla u}2^2+\tfrac\lambda{p-2}\,\nrmS u2^2\)^\theta\(\nrmS u2^2\)^{1-\theta}\ge\(\tfrac{\mu(\lambda)}{p-2}\)^\theta\,\nrmS up^2\,.
\ee
(ii) \emph{Weighted interpolation inequalities on $\S^d$.} Let $d\ge1$, $n\in(d,+\infty)$, \hbox{$\alpha>0$}, and $p\in[1,2)\cup(2,+\infty)$ with $p\le2^\star:=2\,n/(n-2)$ if $n>2$. On $\S^d$, we introduce cylindrical coordinates $(z,\omega)\in[-1,1]\times\S^{d-1}$ and consider the probability measure $d\sigma_n=Z_n^{-1}\,(1-z^2)^{(n-2)/2}\,dz\,d\omega$ normalized such that $d\sigma_n=Z_d\,Z_n^{-1}\,(1-z^2)^{(n-d)/2}\,d\sigma$. If $'$ and $\nabla$ denote the derivatives with respect to $z\in[-1,1]$ and $\omega\in\S^{d-1}$, and $\DD u:=\big(\alpha\,\sqrt{1-z^2}\,u',\frac1{\sqrt{1-z^2}}\nabla u\big)$, then for some constant $\mathcal C_{\alpha,n}(p)>0$, we~have
\be{Ineq:WII}
\nrmSn{\DD u}2^2\ge\frac{\mathcal C_{\alpha,n}(p)}{p-2}\(\nrmSn up^2-\nrmSn u2^2\)
\ee
for any function $u\in\mathrm H^1(\S^d,d\sigma_n)$.
We shall next focus on the critical case $p=2\,n/(n-2)$, in view of (iii).\\
(iii) \emph{Critical Caffarelli-Kohn-Nirenberg inequalities on $\R^d$.} Let $b\in(a+1/2,a+1)$ and $a<-\,1/2$ if $d=1$, $a\le b\le a+1$ and $a<a_c:=(d-2)/2$ if $d\ge2$, with $a<b$ if $d=2$. Assume that $p=d/(b-a+a_c)$. Then we have
\be{Ineq:CKN}
\ird{\frac{|\nabla v|^2}{|x|^{2\,a}}}\ge\mathsf C_{a,b}\(\kern6pt\ird{\frac{|v|^p}{|x|^{b\,p}}}\)^{2/p}\quad\forall\,v\in\mathcal D_{a,b}(\R^d)\,.
\ee
Here $\mathsf C_{a,b}>0$ denotes the optimal constant in~\eqref{Ineq:CKN} and the space $\mathcal D_{a,b}(\R^d)$ is defined by the completion of smooth compactly supported functions with respect to the natural norm.

\medskip Our goal is to apply the \emph{carr\'e du champ} method in order to establish optimality cases and stability results. Assume that $\mu(\lambda)>0$ denotes the optimal constant in~\eqref{Ineq:GNS}. Since $d\sigma$ is a probability measure, we learn that $\mu(\lambda)\le\lambda$ by testing the quotient with constant functions and $\lambda\mapsto\mu(\lambda)$ is a concave increasing function on~$\R^+$. If $d=1$, let $\theta^\#:=3\,(p-2)/(4\,p-7)$. If $d\ge2$, let $2^\#:=\big(2\,d^2+1\big)/(d-1)^2$ and $\theta^\#:=(p-2)\,(d+2)^2/\big(4\,d-1+2\,(5\,d+1)\,(p-2)-(d-1)^2\,(p-2)^2\big)$. Notice that $\theta_\star<\theta^\#$ and $\theta^\#<1$ if and only if $p<2^\#$. By convention, we shall write $2^*=+\infty$ if $d=1$ or $d=2$.
\begin{theorem}\label{Thm1} In~\eqref{Ineq:GNS}, if $p\in(2,2^*)$ and $\theta\ge\min\{1,\theta^\#$\}, we have
\[
d\,\theta=\max\big\{\lambda>0\,:\,\mu(\lambda)=\lambda\big\}\,.
\]
\end{theorem}
\noindent This result is known from~\cite{1991,MR1230930} if $\theta=1$, \cite{Dolbeault_2020b} if $\theta=\theta^\#$ and~\cite{SBI} if $\theta>\min\{1,\theta^\#\}$ using an indirect computation based on improved entropy -- entropy production inequalities that goes back for instance to~\cite[Theorem~2]{MR2152502} and~\cite[Theorem 3.1]{MR2375056}, and was later implemented in the case of the sphere in~\cite{MR3177759}. In this paper we provide a simplified proof based on the direct implementation of the \emph{carr\'e du champ} method. 

Now let us turn our attention to Inequality~\eqref{Ineq:WII}. If $d=1$, we know from~\cite{MR4548855} that $\mathcal C_{\alpha,n}(p)=n\,\alpha^2$ for any $p\in[1,2)\cup(2,+\infty)$ with $p\le2^\star$ if $n>2$. More interesting is the case $d\ge2$.
Let $\alpha_{\rm FS}:=\sqrt{(d-1)/(n-1)}$ and
\be{lambdastar}
\lambda_\star:=\min\left\{n\,\alpha^2,\,d-1+\tfrac\alpha2\(\sqrt{\alpha^2\,(n-2)^2+4\,(d-1)}-(n-2)\,\alpha\)\right\}.
\ee
To our knowledge, the next result is entirely new.
\begin{theorem}\label{Thm2} For any $n>d\ge2$, $\alpha\in(0,\alpha_{\rm FS}]$ and $p\in[1,2^\star]$ with $2^\star=2\,n/(n-2)$, there is a positive optimal constant $\mathcal C_{\alpha,n}(p)$ in~\eqref{Ineq:WII} such that
\[
\frac12\,p\,(n-2)\,\alpha^2=\frac{p}{2^\star}\,\mathcal C_{\alpha,n}(2^\star)\le\mathcal C_{\alpha,n}(p)\le\mathcal C_{\alpha,n}(2^\star)=\lambda_\star\,,
\]
\end{theorem}
\noindent For any admissible $p>2$, we can indeed characterize $\mathcal C_{\alpha,n}$ as $\max\big\{\lambda>0\,:\,\mu_{\alpha,n}(\lambda)=\lambda\big\}$ where, for any $\lambda>0$, $\mu_{\alpha,n}(\lambda)$ stands for the optimal constant in
\be{Ineq:WII-lambda}
\nrmSn{\DD u}2^2+\frac\lambda{p-2}\,\nrmSn u2^2\ge\frac{\mu_{\alpha,n}(\lambda)}{p-2}\,\nrmSn up^2\,.
\ee
Since $d\sigma_n$ is a probability measure, we know that $\mu_{\alpha,n}(\lambda)\le\lambda$ and optimal functions are all constant if $\lambda<\mathcal C_{\alpha,n}$. On the contrary, if $\lambda>\mathcal C_{\alpha,n}$, equality cases in~\eqref{Ineq:WII} are achieved only by non-constant functions, which are \emph{not} symmetric, that is, not invariant under rotations: we shall say that \emph{symmetry breaking} occurs. If $1<p<2$, there is a similar result except that one has to exchange $\nrmSn u2^2$ and $\nrmSn up^2$ and consider $\lambda\mapsto\lambda_{\alpha,n}(\mu)$.

Concerning Inequality~\eqref{Ineq:CKN}, there is a similar discussion for any admissible $p=2\,d/(d-2+2\,(b-a))$ and $\alpha=(1+a-b)\,(a_c-a)/(a_c-a+b)$ to the symmetry breaking issue in Caffarelli-Kohn-Nirenberg inequalities.
\begin{theorem}\label{Thm3} Assume that $d\ge2$, $a<a_c$ and $a<b<a+1$. \emph{Symmetry breaking}, \emph{i.e.}, the fact that optimality is not achieved by radial functions, occurs in~\eqref{Ineq:CKN} if and only if 
\[
b<b_{\mathrm{FS}}(a):=\frac{d\,(a_c-a)}{2\,\sqrt{(a_c-a)^2+d-1}}+a-a_c\,.
\]
\end{theorem}
\noindent Symmetry breaking for $b<b_{\mathrm{FS}}(a)$ (or $\alpha>\alpha_{\rm FS}$) goes back to the work~\cite{MR1973285} by V.~Felli  and M.~Schneider while the main result of~\cite{MR3570296} is that, for any $b\ge b_{\mathrm{FS}}(a)$, equality is achieved up to a sign only by the functions
\[
v_{A,B}(x)=\(A+B\,|x|^{2\alpha}\)^{-\frac{n-2}2}\quad\forall\,x\in\R^d\,,\quad(A,B)\in(0,+\infty)^2\,.
\]
See~\cite{MR1973285,MR3570296} for earlier partial results. An important point of this paper is that Theorems~\ref{Thm2} and~\ref{Thm3} are equivalent if $n=2\,p/(p-2)$. If $b\ge b_{\mathrm{FS}}(a)$, the optimal constant in~\eqref{Ineq:CKN} is then achieved by $v_{1,1}$. This observation provides us with an explicit expression of $\mathsf C_{a,b}$ in terms of $\Gamma$ functions that can be found, \emph{e.g.}, in~\cite[Corollary~1.3]{MR3570296}.

Although the main argument in~\cite{MR3570296} is heuristically based on nonlinear parabolic flows and entropy methods, the proof of~\cite{MR3570296} is restricted to a stationary framework and relies on elliptic tools. Here we give a first complete result based on a $t$-dependent flow and a generalized \emph{carré du champ} computation directly written in the \emph{pressure} variable, in the setting of Theorem~\ref{Thm2}, which is rigorous for any integer $n$ and formal otherwise. This pressure variable is often used in statements, but not in the proofs that have been published so far.

This paper is organized as follows. In Section~\ref{Sec:Gamma2}, we provide a detailed computation of the \emph{carr\'e du champ} applied with nonlinear diffusion equations using the \emph{pressure variable} and give a direct proof of Theorem~\ref{Thm1}, without the detour of refined estimates of the remainder terms and improved inequalities as in~\cite{DEKL2014,Dolbeault_2020b}. Section~\ref{Sec:Interp} is devoted to the proof of Theorem~\ref{Thm2} which relies on convexity and spectral estimates, with an explicit symmetry breaking range for~\eqref{Ineq:WII-lambda} (see Corollary~\ref{Cor:SymmetryBreaking}) and the important observation that Inequality~\eqref{Ineq:CKN} can be rewritten as a critical case in~\eqref{Ineq:WII-lambda}. The Caffarelli-Kohn-Nirenberg~\eqref{Ineq:CKN} is studied from the point of view of the \emph{carr\'e du champ} method in Section~\ref{Sec:CKN}.

\section{\emph{Carr\'e du champ} method and pressure variable on \texorpdfstring{$\S^d$}{Sd}}\label{Sec:Gamma2}

As a first step, we apply the \emph{carr\'e du champ} method on the sphere~$\S^d$ with the uniform probability measure $d\sigma$ to the deficit of Inequality~\eqref{Ineq:GNS} when $\theta=1$. We perform all computations using the \emph{pressure variable} and give some details which will be crucial to get sharp estimates in the other sections of this paper.

\subsection{The strategy}\label{Sec:CarreDuChamp-strategy}

Let us consider a smooth, positive solution to the nonlinear diffusion equation
\be{FDE}
\frac{\partial\rho}{\partial t}=\Delta\rho^m
\ee
with initial datum $\rho(t=0,\cdot)=|u_0|^p$ for some parameter
\be{range}
m\in\big[m_-(d,p),m_+(d,p)\big]
\ee
with the additional condition that $m>0$ if $d=1$, where
\be{mpm}
m_\pm(d,p):=\frac1{(d+2)\,p}\(d\,p+2\pm2\,\sqrt{d\,(p-1)\,\big(2\,d-p\,(d-2)\big)}\,\).
\ee
Equation~\eqref{FDE} is either of \emph{fast diffusion} (with $m<1$) or \emph{porous medium} (with $m>1$) type. Here $-\,\Delta$ denotes the Laplace-Beltrami operator. The strategy of the nonlinear ($m\neq1$) extension of the \emph{carr\'e du champ} method is to prove that the functional
\be{Flambda}
\mathcal F_\lambda[u]:=\nrmS{\nabla u}2^2-\frac\lambda{p-2}\(\nrmS up^2-\nrmS u2^2\)
\ee
is monotone non-increasing if $\rho=|u|^p$ solves~\eqref{FDE} and $\lambda\le d$. Since $\isd\rho$ does not depend on $t$, then $\nrmS up$ is conserved. In order to compute $\frac d{dt}\nrmS{\nabla u}2$, it is convenient to introduce the \emph{pressure variable}
\be{pressure}
\mathsf P:=\frac m{1-m}\,\rho^{m-1}\,.
\ee
Notice that $\mathsf P$ can be defined up to an additive constant, and up to a sign (here we take the convention that $\mathsf P$ is nonnegative). The case $m=1$ of the linear heat flow is also covered by taking $\mathsf P=-\,\log\rho$, seen as the limit as $m\to1$ of $\frac m{1-m}\(\rho^{m-1}-1\)$. Since the linear case only requires straightforward changes, we shall assume that $m\neq1$ without further notice.
\begin{proposition}\label{Prop:strategy} With the above notation, if $m>0$ satisfies~\eqref{range} and $\lambda\le d$, then
\[
\frac d{dt}\mathcal F_\lambda[u(t,\cdot)]\le0\quad\mbox{and}\quad\lim_{t\to+\infty}\mathcal F_\lambda[u(t,\cdot)]=0\,.
\]
\end{proposition}
\noindent This result proves that $\mathcal F_\lambda[u_0]\ge0$ for an arbitrary $u_0\in\mathrm H^1(\S^d,d\sigma)$, \emph{i.e.}, this is a proof of Inequality~\eqref{Ineq:GNS} written for $u_0$. It is not original and earlier proofs can be found for instance in~\cite{1991,MR2381156,DEKL2014}. Because of the regularizing effects of the parabolic equation, solutions are smooth for any $t>0$. An approximation scheme has to be used for initial data in $\mathrm H^1(\S^d,d\sigma)$. These observations are classical and will not be detailed here. The originality of our proof of Proposition~\ref{Prop:strategy} is that all computations are done directly in terms of the \emph{pressure variable}~\eqref{pressure}. To our knowledge, this is new and will be very convenient for the other results of the paper.

\subsection{The key computations in pressure variables}\label{Sec:Pressure}

On $\mathbb S^d$, we evolve $\rho=|u|^p$ by the fast diffusion equation~\eqref{FDE}, that is,
\be{eq:2}
\frac{\partial\rho}{\partial t}+\nabla\cdot\(\rho\,\nabla\mathsf P\)=0
\ee
using the \emph{pressure variable} $\mathsf P$ given by~\eqref{pressure}. The function $\mathsf P$ solves
\be{eq:3}
\frac{\partial\mathsf P}{\partial t}=(1-m)\,\mathsf P\,\Delta\mathsf P-\,|\nabla\mathsf P|^2\,.
\ee
Our goal is to rewrite $\isd{|u|^2}$, $\isd{|\nabla u|^2}$ and their time derivatives in terms of $\rho=|u|^p$ and $\mathsf P$. Let
\be{eq:q}
q:=\frac2p+1-m\,,
\ee
\be{R}
\mathcal R[u]:=\isd{\rho^q\(\frac1q\,\mathsf K_d[\mathsf P]-d\,|\nabla\mathsf P|^2\)}\,,
\ee
and
\be{Kd}
\mathsf K_d[\mathsf P]:=-\,\frac12\,(q-1-m)\,\Delta(|\nabla\mathsf P|^2)-(1-m)\,(\Delta\mathsf P)^2-(q+1-m)\,\nabla\mathsf P\cdot\nabla\Delta\mathsf P+(q+1-m)\,\frac{q\,(q-m)}{2\,(1-m)^2}\,\frac{|\nabla\mathsf P|^4}{\mathsf P^2}\,.
\ee
\begin{lemma}\label{Lem:KSd} With the above notation, we have
\be{Eqn:K}
\frac d{dt}\(\kern6pt\isd{|\nabla u|^2}+\frac d{p-2}\isd{u^2}\)=-\,\frac2{m\,p^2}\,\mathcal R[u]\,.
\ee
\end{lemma}
\begin{proof} Since $\rho\,\mathsf P=\frac m{1-m}\,\rho^m$, we have
\be{eq:1}
\nabla\rho=-\,\frac1m\,\rho^{2-m}\,\nabla\mathsf P\quad\mbox{and}\quad\nabla\rho^m=-\,\rho\,\nabla\mathsf P\,.
\ee
Recalling that $|u|^2=\rho^{2/p}$, it is elementary to observe that
\[
\isd{|u|^2}=\frac{(1-m)^2}{m^2}\isd{\rho^{q+1-m}\,|\mathsf P|^2}\,,
\]
and
\be{eq:4}
\frac d{dt}\isd{|u|^2}=2\,\frac{p-2}{m\,p^2}\isd{\rho^q\,|\nabla\mathsf P|^2}\,,
\ee
using~\eqref{eq:2},~\eqref{eq:1} and an integration by parts. Similarly, we have
\[
\isd{|\nabla u|^2}=\frac1{m^2\,p^2}\isd{\rho^{q+1-m}\,|\nabla\mathsf P|^2}
\]
and the corresponding time derivative is given by
\begin{align*}
&\frac d{dt}\isd{\rho^{q+1-m}\,|\nabla\mathsf P|^2}=(q+1-m)\isd{\rho^{q-m}\,\frac{\partial\rho}{\partial t}\,|\nabla\mathsf P|^2}-2\isd{\nabla\cdot(\rho^{q+1-m}\,\nabla\mathsf P)\,\frac{\partial\mathsf P}{\partial t}}\\
&=\,-\,(q+1-m)\isd{\rho^{q-m}\,\nabla\cdot(\rho\,\nabla\mathsf P)\,|\nabla\mathsf P|^2}-2\isd{\nabla\cdot(\rho^{q+1-m}\,\nabla\mathsf P)\((1-m)\,\mathsf P\,\Delta\mathsf P-|\nabla\mathsf P|^2\)}\\
&=\,-\,(q-1-m)\isd{\nabla\cdot(\rho^{q+1-m}\,\nabla\mathsf P)\,|\nabla\mathsf P|^2}-2\,(1-m)\isd{\nabla\cdot(\rho^{q+1-m}\,\nabla\mathsf P)\,\mathsf P\,\Delta\mathsf P}\\
&\qquad-\,m\,(q+1-m)\,\frac{q-m}{(1-m)^2}\isd{\rho^q\,\frac{|\nabla\mathsf P|^4}{\mathsf P^2}}
\end{align*}
using~\eqref{eq:2},~\eqref{eq:3},~\eqref{eq:1}, integrations by parts and the identity
\[
\nabla\cdot(\rho^{q+1-m}\,\nabla\mathsf P)=\rho^{q-m}\,\nabla\cdot(\rho\,\nabla\mathsf P)+(q-m)\,\rho^{q-m}\,\nabla\rho\cdot\nabla\mathsf P=\rho^{q-m}\,\nabla\cdot(\rho\,\nabla\mathsf P)-\frac{m\,(q-m)}{(1-m)^2}\,\rho^q\,\frac{|\nabla\mathsf P|^2}{\mathsf P^2}\,.
\]
Notice that this identity also proves that
\be{IPP:1}
\isd{\rho^{q+1-m}\,\nabla\mathsf P\cdot\nabla(|\nabla\mathsf P|^2)}=\frac{m\,(q-m)}{(1-m)^2}\isd{\rho^q\,\frac{|\nabla\mathsf P|^4}{\mathsf P^2}}-\isd{\rho^{q-m}\,\nabla\cdot\(\rho\,\nabla\mathsf P\)|\nabla\mathsf P|^2}\,.
\ee
As a consequence of
\be{rho:q}
\rho^{q+1-m}\,\nabla\mathsf P=-\,\frac mq\,\nabla\(\rho^q\),
\ee
we have
\begin{align*}
\frac d{dt}&\isd{\rho^{q+1-m}\,|\nabla\mathsf P|^2}+m\,(q+1-m)\,\frac{q-m}{(1-m)^2}\isd{\rho^q\,\frac{|\nabla\mathsf P|^4}{\mathsf P^2}}\\
&=\,(q-1-m)\isd{\rho^{q+1-m}\,\nabla\mathsf P\cdot\nabla(|\nabla\mathsf P|^2)}-2\,(1-m)\isd{\nabla\cdot(\rho^{q+1-m}\,\nabla\mathsf P)\,\mathsf P\,\Delta\mathsf P}\\
&=\,-\,(q-1-m)\,\frac mq\isd{\nabla\(\rho^q\)\cdot\nabla(|\nabla\mathsf P|^2)}+2\,(1-m)\,\frac mq\isd{\Delta\(\rho^q\)\mathsf P\,\Delta\mathsf P}
\end{align*}
where
\begin{align*}
\isd{\Delta(\rho^q)\,\mathsf P\,\Delta\mathsf P}&=\,-\isd{\nabla(\rho^q)\cdot\nabla\(\mathsf P\,\Delta\mathsf P\)}\\
&=\,-\isd{\nabla(\rho^q)\cdot\nabla\mathsf P\,\Delta\mathsf P}-\isd{\nabla(\rho^q)\cdot\mathsf P\,\nabla(\Delta\mathsf P)}\\
&=\isd{\rho^q\,(\Delta\mathsf P)^2}+\isd{\rho^q\,\nabla\mathsf P\,\cdot\nabla(\Delta\mathsf P)}-\isd{\nabla(\rho^q)\cdot\mathsf P\,\nabla(\Delta\mathsf P)}\\
&=\isd{\rho^q\,(\Delta\mathsf P)^2}+\frac{q+1-m}{1-m}\isd{\rho^q\,\nabla\mathsf P\,\cdot\nabla(\Delta\mathsf P)}
\end{align*}
using~\eqref{rho:q}. Expanding $\rho\,\nabla\mathsf P$ and using~\eqref{eq:1} shows that
\[
\rho^{q-m}\,\nabla\cdot\(\rho\,\nabla\mathsf P\)=\rho^{q+1-m}\(\frac{\nabla\rho\cdot\nabla\mathsf P}\rho+\Delta\mathsf P\)=\frac m{1-m}\,\frac{\rho^q}{\mathsf P}\(\frac1{m-1}\,\frac{|\nabla\mathsf P|^2}{\mathsf P}+\Delta\mathsf P\)
\]
and
\be{Expansion}
\isd{\rho^{q-m}\,\nabla\cdot\(\rho\,\nabla\mathsf P\)|\nabla\mathsf P|^2}=\frac m{1-m}\isd{\rho^q\(\frac1{m-1}\,\frac{|\nabla\mathsf P|^4}{\mathsf P^2}+\Delta\mathsf P\,\frac{|\nabla\mathsf P|^2}{\mathsf P}\)}\,.
\ee
Collecting terms, we end up with
\[
\begin{aligned}
&\frac d{dt}\isd{\rho^{q+1-m}\,|\nabla\mathsf P|^2}+m\,(q+1-m)\,\frac{q-m}{(1-m)^2}\isd{\rho^q\,\frac{|\nabla\mathsf P|^4}{\mathsf P^2}}\\
&=\,\frac mq\isd{\rho^q\,\Big((q-1-m)\,\Delta(|\nabla\mathsf P|^2)+2\,(1-m)\,(\Delta\mathsf P)^2\Big)}+2\,(q+1-m)\,\frac mq\isd{\rho^q\,\Big(\nabla\mathsf P\cdot\nabla\Delta\mathsf P\Big)}\,.
\end{aligned}
\]
Taking~\eqref{eq:4} into account completes the proof.
\end{proof}

\subsection{An elimination}\label{Sec:Elimination}

Our next goal is to compute $R:=\mathcal R[u]$ defined by~\eqref{R} using various identities obtained in Section~\ref{Sec:Pressure}. Let us adopt the notations
\[
\begin{array}{lll}
A:=\kern-4pt\isd{\rho^q\,\Delta(|\nabla\mathsf P|^2)}\,,\quad & B:=\isd{\rho^{q+1-m}\,\nabla\mathsf P\cdot\nabla\(\,\mathsf P\,\Delta\mathsf P\)}\,,&\\
H:=\isd{\rho^q\,\|\mathrm H\mathsf P\|^2}\,,\; & L:=\isd{\rho^q\,\|\mathrm L\mathsf P\|^2}\,,\; & D:=\isd{\rho^q\(\Delta\mathsf P\)^2}\,,\\
X:=\isd{\rho^q|\nabla\mathsf P|^2}\,,\; & Y:=\isd{\rho^q\,\nabla\mathsf P\cdot\nabla\Delta\mathsf P}\,,& Z:=\isd{\rho^q\,\Delta\mathsf P\,\frac{|\nabla\mathsf P|^2}{\mathsf P}}\,,\\
M:=\isd{\rho^q\,\|\mathrm M\mathsf P\|^2}\,,\; & N:=\isd{\rho^q\,\mathrm L\mathsf P:\mathrm M\mathsf P}\,,\; & Q:=\isd{\rho^q\,\frac{|\nabla\mathsf P|^4}{\mathsf P^2}}\,.
\end{array}
\]
Here $\|\mathrm A\|^2:=\mathrm A:\mathrm A=\mathrm{Trace}(\mathrm A^2)$, $\mathrm H\mathsf P$ denotes the Hessian of $\mathsf P$,
\[
\mathrm L\mathsf P:=\mathrm H\mathsf P-\frac1d\,\Delta\mathsf P\,\mathrm{Id}\quad\mbox{and}\quad\mathrm M\mathsf P:=\frac{\nabla\mathsf P\otimes\nabla\mathsf P}{\mathsf P}-\frac1d\,\frac{|\nabla\mathsf P|^2}{\mathsf P}\,\mathrm{Id}
\]
and we can rewrite $R=\mathcal R[u]$ using
\be{Eqn:K2}
q\,R+\frac12\,(q-1-m)\,A+(1-m)\,D+(q+1-m)\,Y-\frac12\,(q+1-m)\,\frac{q\,(q-m)}{(1-m)^2}\,Q+d\,q\,X=0\,.
\ee
\begin{lemma}\label{Lem:K} With this notation, for $d\geq 2,$ we obtain $R=\mathsf a\,L-2\,\mathsf b\,N+\mathsf c\,M\ge0$ with
\be{abc}
\mathsf a=\frac d{d-1}\,,\quad\mathsf b=d\,\frac{2\,(2\,d+1)-p\,\big((d+2)\,m+d-4\big)}{2\(d^2+d-2\)(1-m)\,p}\,,\quad\mathsf c=d\,\frac{\big(2\,d-p\,(d-2)\big)\,\big(1+(1-m)\,p\big)}{\(d^2+d-2\)(1-m)^2\,p^2}\,.
\ee
\end{lemma}
\begin{proof} To achieve the result, we have to collect various relations between the integral quantities and perform an algebraic elimination.

\noindent$\bullet$ From the pointwise identities
\[
\|\mathrm H\mathsf P\|^2-\frac1d\,(\Delta\mathsf P)^2=\left\|\mathrm H\mathsf P-\tfrac1d\,\Delta\mathsf P\,\mathrm{Id}\right\|^2=\|\mathrm L\mathsf P\|^2\;\mbox{and}\;\|\mathrm M\mathsf P\|^2=\frac{d-1}d\,\frac{|\nabla\mathsf P|^4}{\mathsf P^2}\,,
\]
we deduce that
\be{IdBE:1}
H=L+\frac Dd\quad\mbox{and}\quad M=\frac{d-1}d\,Q\,.
\ee
\noindent$\bullet$ From the Bochner-Lichnerowicz-Weitzenb\"ock formula
\[
\frac12\Delta(|\nabla\mathsf P|^2)=\|\mathrm H\mathsf P\|^2+\nabla\mathsf P\cdot\nabla\Delta\mathsf P+(d-1)\,|\nabla\mathsf P|^2\,,
\]
we find that
\[
\frac12\isd{\rho^q\,\Delta(|\nabla\mathsf P|^2)}=\isd{\rho^q\,\|\mathrm H\mathsf P\|^2}+\isd{\rho^q\,\nabla\mathsf P\cdot\nabla\(\,\Delta\mathsf P\)}+(d-1)\isd{\rho^q\,|\nabla\mathsf P|^2}\,,
\]
that is,
\be{IdBE:2}
\frac A2=H+Y+(d-1)\,X\,.
\ee
\noindent$\bullet$ On the other hand, using~\eqref{rho:q}, we read from~\eqref{IPP:1} and~\eqref{Expansion} that
\[
\frac mq\isd{\rho^q\,\Delta(|\nabla\mathsf P|^2)}=\frac{m\,(q-m)}{(1-m)^2}\isd{\rho^q\,\frac{|\nabla\mathsf P|^4}{\mathsf P^2}}
-\frac m{1-m}\isd{\rho^q\(\frac1{m-1}\,\frac{|\nabla\mathsf P|^4}{\mathsf P^2}+\Delta\mathsf P\,\frac{|\nabla\mathsf P|^2}{\mathsf P}\)}\,,
\]
that is,
\be{IdBE:3}
\frac Aq=\frac{q+1-m}{(1-m)^2}\,Q-\frac1{1-m}\,Z\,.
\ee

\noindent$\bullet$ Distributing derivatives shows that
\[
\nabla\mathsf P\cdot\nabla\(\,\mathsf P\,\Delta\mathsf P\)=\frac m{1-m}\,\rho^{m-1}\,\frac{\nabla\mathsf P}{\mathsf P}\cdot\big(\nabla\mathsf P\,\Delta\mathsf P+\mathsf P\,\nabla(\Delta\mathsf P\big)\,.
\]
With an integration against $\rho^{q+1-m}$, we obtain
\be{IdBE:4}
B=\frac m{1-m}\,(Y+Z)\,.
\ee

\noindent$\bullet$ A simple integration by parts shows that
\[
\isd{\rho^{q+1-m}\,\nabla\mathsf P\cdot\nabla\(\,\mathsf P\,\Delta\mathsf P\)}=\frac{(q+1-m)\,m}{(1-m)^2}\isd{\rho^q\,\Delta\mathsf P\,\frac{|\nabla\mathsf P|^2}{\mathsf P}}-\frac m{1-m}\isd{\rho^q\(\Delta\mathsf P\)^2}\,,
\]
that is,
\be{IdBE:5}
B=\frac{(q+1-m)\,m}{(1-m)^2}\,Z-\frac m{1-m}\,D\,,
\ee
and
\[
\isd{\rho^q\,\Delta(|\nabla\mathsf P|^2)}=-\,2\isd{\mathrm H\mathsf P:\nabla\mathsf P\otimes\nabla\(\rho^q\)}=\frac{2\,q}{1-m}\isd{\rho^q\,\mathrm H\mathsf P:\frac{\nabla\mathsf P\otimes\nabla\mathsf P}{\mathsf P}}\,,
\]
which amounts to
\be{IdBE:6}
A=\frac{2\,q}{1-m}\(N+\frac Zd\).
\ee
Taking into account~\eqref{IdBE:1},~\eqref{IdBE:2},~\eqref{IdBE:3},~\eqref{IdBE:4},~\eqref{IdBE:5} and~\eqref{IdBE:6}, tedious but elementary computations show that $R=\mathsf a\,L-2\,\mathsf b\,N+\mathsf c\,M$ with $\mathsf a$, $\mathsf b$ and $\mathsf c$ given by~\eqref{abc}. All other quantities: $A$, $B$, $Y$, $Z$, $D$, $H$, $Q$, also have explicit expressions which are listed below.
\end{proof}

\bigskip For completeness and as it is useful for later computations, let us list the explicit expressions of all other quantities. Using the same notation as above,~\eqref{Eqn:K2},~\eqref{IdBE:1},~\eqref{IdBE:2},~\eqref{IdBE:3}, \eqref{IdBE:4},~\eqref{IdBE:5} and~\eqref{IdBE:6} can be used to eliminate all other quantities in terms of $L$, $M$, $N$, $X$ and $\alpha=(1-m)\,p$ according to
\begin{align*}
&A=\frac{2\,d\,(\alpha+2)}{(d-1)\,(d+2)\,\alpha^2}\,\Big(2\,\big(1+\alpha\big)\,M)+\alpha\,(d-1)\,N\Big)\,,\\
&B=\frac{d\,m}{(d-1)\,(d+2)\,(1-m)\,\alpha}\,\Big(-(d+2)\,\alpha\,\big(L+(d-1)\,X\big)+\,2\,d\,(1+\alpha)\,M+\big(2\,(d+2)-(d-4)\,\alpha\big)\,N)\,,\\
&Y=\frac d{(d-1)\,\alpha}\Big(-\alpha\,\big(L+(d-1)\,X\big)+\big(2+\alpha\big)\,N\Big)\,,\\
&Z=\frac{2\,d}{(d-1)\,(d+2)\,\alpha}\,\Big(d\,\big(1+\alpha\big)\,M-\alpha\,(d-1)\,N\Big)\,,\\
&D=\frac d{d-1}\,\big(L+(d-1)\,X\big)+\frac{2\,d^2\,(1+\alpha)\,(2+\alpha)}{(d-1)\,(d+2)\,\alpha^2}\,M-\frac{3\,d^2\,(2+\alpha)}{(d-1)\,(d+2)\,\alpha}\,N\,,\\
&H=\frac1{(d-1)\,(d+2)\,\alpha^2}\Big((d+2)\,\alpha^2\,\big(d\,L+(d-1)\,X\big)+2\,d\,(1+\alpha)\,(2+\alpha)\,M-3\,d\,(2+\alpha)\,\alpha\,N\Big)\,,\\
&Q=\frac{d\,M}{d-1}\quad\mbox{and}\quad R=\mathsf a\,L-2\,\mathsf b\,N+\mathsf c\,M\mbox{ with }\mathsf a,\mathsf b,\mathsf c\mbox{ as in }\eqref{abc}\,.
\end{align*}

\subsection{Monotonicity along the flow}\label{Sec:Monotonicity}

The first consequence of Lemma~\ref{Lem:K} and Identity~\eqref{mathcalK} is a classical result for~\eqref{Ineq:GNS} in the case $\theta=1$, which takes a remarkably simple form when written in terms of the pressure variable.
\begin{proposition}\label{Prop:Gamma2} With $\mathsf a$, $\mathsf b$, $\mathsf c$ and $\mathcal R$ defined by~\eqref{abc}and~\eqref{R}, 
\be{mathcalK}
\mathcal R[u]=\mathsf a\isd{\rho^q\,\left\|\mathrm L\mathsf P-\tfrac{\mathsf b}{\mathsf a}\,\mathrm M\mathsf P\right\|^2}+\tfrac{d-1}d\,\gamma(m,p)\isd{\rho^q\,\frac{|\nabla\mathsf P|^4}{\mathsf P^2}}
\ee
where, with $m_\pm$ defined by~\eqref{mpm}, $\gamma(m,p)=\mathsf c-\mathsf b^2/\mathsf a$ is nonnegative if and only if $1\le p\le2^*$, $m>0$ if $d=1$ and $m_-(d,p)\le m\le m_+(d,p)$.
\end{proposition}
\begin{proof} According to Lemma~\ref{Lem:K}, the reduced discriminant condition \hbox{$\mathsf b^2-\mathsf a\,\mathsf c\le0$} determines the admissible range $m_-(d,p)\le m\le m_+(d,p)$ for which \hbox{$\mathcal R[u]\ge0$}. The expression of $\gamma(m,p)$ is explicit:
\be{gamma}
\gamma(m,p)=\frac{d\,\big(m-m_-(d,p)\big)\,\big(m_+(d,p)-m\big)}{4\,(d-1)\,(m-1)^2}
\ee
and $\gamma(m,p)=0$ means with $m=m_\pm(d,p)$ as in~\eqref{mpm}.\end{proof}
\begin{proposition}\label{Prop:ExpDecayFisher1} Let $d\ge2$, $p\ge1$ if $d=2$, $m>0$, $p\in[1,2^*]$ if $d\ge3$, and $\mathcal F_\lambda$ defined by~\eqref{Flambda}. With $q$ as in~\eqref{eq:q}, $m_\pm=m_\pm(d,p)$ given by~\eqref{mpm} and $\gamma(m,p)$ as in~\eqref{gamma}, any smooth positive solution $\rho=|u|^p$ of~\eqref{eq:2} is such that
\[
\frac d{dt}\mathcal F_\lambda\big[u(t,\cdot)\big]\le-\,\frac{2\,(d-\lambda)}{m\,p^2}\!\isd{\rho^q\,|\nabla \mathsf P|^2}
-\frac{2\,\gamma(m,p)}{m\,p^2}\,\frac{d-1}d\!\isd{\rho^q\,\frac{|\nabla \mathsf P|^4}{\mathsf P^2}}
\]
with $\gamma(m,p)>0$ if and only if $m_-<m<m_+$ (with $m>0$ if $d=1$) and $\gamma\big(m_\pm(d,p),p\big)=0$.
\end{proposition}
\begin{proof} If $\rho=|u|^p$ solves~\eqref{eq:2}, with $\mathcal F_\lambda$ and $\mathcal R$ defined respectively by~\eqref{Flambda} and~\eqref{R}, we read from~\eqref{Eqn:K} and~\eqref{eq:4} that
\[
\frac d{dt}\mathcal F_\lambda[u(t,\cdot)]=-\,\frac2{m\,p^2}\(\mathcal R[u]+(d-\lambda)\isd{\rho^q\,|\nabla\mathsf P|^2}\)
\]
which proves the result by Proposition~\ref{Prop:Gamma2}.
\end{proof}

\begin{proof}[Proof of Proposition~\ref{Prop:strategy}] If $\lambda\le d$ and~\eqref{eq:2} is supplemented with a smooth initial datum $\rho(0,\cdot)=|u(0,\cdot)|^p$, it follows from Lemma~\ref{Lem:KSd} and Proposition~\ref{Prop:ExpDecayFisher1} that $t\mapsto\mathcal F_\lambda[u(t,\cdot)]$ is monotone nonincreasing and
\[
\mathcal F_\lambda\big[u(0,\cdot)\big]\ge\mathcal F_\lambda\big[u(t,\cdot)\big]=\lim_{s\to+\infty}\mathcal F_\lambda\big[u(s,\cdot)\big]=0\quad\forall\,t\ge0\,.
\]
The limit as $t\to+\infty$ can be identified by analyzing $\mathcal R[u]=0$, with $\mathcal R$ defined by~\eqref{R}, thus proving that $u$ is a constant if $p<2^*$. In the case $p=2^*$, because of conformal invariance, identifying $u$ as a constant can be done either by studying the limit as $t\to+\infty$ of a solution of~\eqref{eq:2}, or by using the detailed expression of $\mathcal R[u]$ given by~\eqref{mathcalK}. Alternatively, the inequality is obtained for smooth positive functions by taking the limit as $p\to2^*_-$. In practice, if $m>0$ and $m_-(d,p)<m<m_+(d,p)$, then $\gamma(m,p)>0$, which proves that~$\mathsf P$ converges to a constant. If $m=m_\pm(d,p)$, we learn from Proposition~\ref{Prop:Gamma2} that $\mathrm L\mathsf P-\tfrac{\mathsf b}{\mathsf a}\,\mathrm M$ converges to $0$, so that the limit of $\mathsf P$ is also constant. Notice that \hbox{$\mathsf b(d,2^*)=0$}. Altogether, this proves~\eqref{Ineq:GNS} with $\theta=1$ for smooth initial data. The result can then be extended by density to functions in $\mathrm H^1(\S^d)$. \end{proof}

Although this proof (using only the pressure variable) does not seem to be available in the literature, up to the change of variables detailed in Appendix~\ref{Appendix:beta}, this is a well known strategy for proving~\eqref{Ineq:GNS}. As already noticed in~\cite{1991}, the result is even stronger as we obtain a rigidity result.
\begin{corollary}\label{Cor:BVV} Assume that $d\ge1$, $p>2$ if $d=1$ or $d=2$, $p\in(2,2^*)$ if $d\ge3$ and $\lambda>0$. Then the unique positive solution to
\[
-(p-2)\,\Delta u+\lambda\(u-u^{p-1}\)=0
\]
on $\S^d$ is $u=1$ if $\lambda\le d$ and $\mu_*(p,\lambda)>d$ for any $\lambda>d$. \end{corollary}
\begin{proof} Take $u$ as initial datum and apply the flow~\eqref{eq:2} for some $m>0$ such that $m_-(d,p)<m<m_+(d,p)$. The conclusion is then straightforward as $u$ is a critical point of $\mathcal F_\lambda$. \end{proof}

\medskip Proposition~\ref{Prop:strategy} already proves Theorem~\ref{Thm1} in the classical case $\theta=1$, with a new and remarkably simple proof when it is written in terms of the pressure variable. A very similar proof applies if $\theta\neq1$, as we shall see next.

\subsection{Gagliardo-Nirenberg-Sobolev inequalities}\label{Sec:GN}

Here we consider the case $\theta\neq1$ in~\eqref{Ineq:GNS} and apply the method directly~to
\[
\mathcal F_{\Lambda,\theta}[u]:=\(\nrmS{\nabla u}2^2+\tfrac\Lambda{p-2}\,\nrmS u2^2\)\nrmS u2^{2\,\frac{1-\theta}\theta}-\tfrac{\Lambda}{p-2}\,\nrmS up^{2/\theta}.
\]
For $m=1$, Proposition~\ref{Prop:ExpDecayFisher1} reads
\[
\frac d{dt}\isd{|\nabla u|^2}\le-\,2\,d\isd{ |\nabla u|^2}-2\,\gamma^\#\isd{\frac{|\nabla u|^4}{|u|^2}}
\]
for $d\ge2$ and $\gamma^\#=(p-2)\,(1-\theta^\#)/\theta^\#$. We recall from Section~\ref{Sec:Intro} that $\theta^\#:=3\,(p-2)/(4\,p-7)$ if $d=1$, and $2^\#:=\big(2\,d^2+1\big)/(d-1)^2$ and $\theta^\#:=(p-2)\,(d+2)^2/\big(4\,d-1+2\,(5\,d+1)\,(p-2)-(d-1)^2\,(p-2)^2\big)$ if $d\ge2$.
\begin{proposition}\label{Prop:ExpDecayFisher} Let $d\ge1$, $p>2$ if $d=1$ or $p\in(2,2^\#)$ if $d\ge2$ and $\theta\ge\theta_*$. Any smooth positive solution $\rho=|u|^p$ of~\eqref{eq:2} with $m=1$ is such that
\[
\frac d{dt}\mathcal F_{\Lambda,\theta}\big[u(t,\cdot)\big]\le-\,\frac{2\,\nu}\theta\,\nrmS u2^{2\,\frac{1-\theta}\theta+2}\,\Big(d\,\theta-\Lambda+(p-2)\,\big(\tfrac\theta{\theta^\#}-1\big)\,\nu[u]\Big)\]
where $\nu[u]:=\nrmS{\nabla u}2^2/\nrmS u2^2$.
\end{proposition}
\begin{proof} We use the Cauchy-Schwarz inequality to write that
\[
\isd{\frac{|\nabla u|^4}{|u|^2}}\ge\nu^2\,\nrmS u2^2
\]
where $\nu=\nu[u]$ and read from Proposition~\ref{Prop:ExpDecayFisher1} that
\[
\frac d{dt}\mathcal F_{\Lambda,\theta}\big[u(t,\cdot)\big]\le-\,2\,\nrmS u2^\frac2\theta\,\Big((d-\Lambda)\,\nu+\big(\gamma^\#-(p-2)\,\tfrac{1-\theta}\theta\big)\,\nu^2-\Lambda\,\tfrac{1-\theta}\theta\,\nu\Big)\,,
\]
which concludes the proof using $\gamma^\#=(p-2)\,(1-\theta^\#)/\theta^\#$.\end{proof}

\begin{proof}[Proof of Theorem~\ref{Thm1}] It follows from Proposition~\ref{Prop:ExpDecayFisher1} that for any $p\in(2,2^\#)$ and $\theta\ge\theta^\#$, we have $\frac d{dt}\mathcal F_{\Lambda,\theta}\big[u(t,\cdot)\big]\le0$ if $\Lambda\le d\,\theta$. Conclusion then holds as in Proposition~\ref{Prop:strategy}.
\end{proof}

\subsection{Yet another technical estimate}\label{Sec:Technical}

For the purpose of weighted inequalities~\eqref{Ineq:WII} and~\eqref{Ineq:WII-lambda} on~$\S^d$, in the critical case
\be{mpq}
m=q=1-\frac1n\quad\mbox{and}\quad n=\frac{2\,p}{p-2}
\ee
we compute
\[
\zeta_{d,p}[\mathsf P]:=\isd{\rho^q\(\frac12\,\Delta(|\nabla\mathsf P|^2)-\nabla\mathsf P\cdot\nabla\Delta\mathsf P-\frac1{n-1}\,(\Delta\mathsf P)^2\)}
\]
as in the proof of Lemma~\ref{Lem:K}, except that the coefficient of $(\Delta\mathsf P)^2$ differs from the previous computations. Using the notations of Section~\ref{Sec:Elimination}
\[
\zeta_{d,p}[\mathsf P]=\frac12\,A-Y-\frac1{n-1}\,D
\]
and the explicit expressions of $A$, $Y$ and $D$, we obtain the following result.
\begin{lemma}\label{Lem:Sd} Assume that $d\ge2$ and $p\in(2,2^*)$. With $m$, $p$ and $q$ satisfying~\eqref{mpq}, we have
\[
\zeta_{d,p}[\mathsf P]=\scA(d,p)\,L-2\,\scB(d,p)\,N+\scC(d,p)\,M+\lambda(d,p)\,X
\]
with
\begin{align*}
&\scA(d,p)=\frac{4\,d}{(d-1)\,(p+2)}\,,&\scB(d,p)=\frac{3\,d\,\big(2\,d+p+2-d\,p\big)}{2\,(d-1)\,(d+2)\,(p-2)}\,,&\\
&\scC(d,p)=\frac{2\,d\,p\,\big(2\,d+p+2-d\,p\big)}{(d-1)\,(d+2)\,(p-2)^2}\,,&\quad\lambda(d,p)=\frac{4\,d}{p+2}\,.&\end{align*}
\end{lemma}
We can rewrite the result of Lemma~\ref{Lem:Sd} as
\[
\zeta_{d,p}[\mathsf P]=\scA\isd{\rho^q\,\left\|\,\mathrm L\mathsf P-\frac{\scB}{\scA}\,\mathrm M\mathsf P\,\right\|^2}+\frac{d-1}{d}\(\scC-\frac{\scB^2}{\scA}\)\isd{\rho^q\,\frac{|\nabla\mathsf P|^4}{\mathsf P^2}}+\lambda(d,p)\isd{\rho^q\,|\nabla\mathsf P|^2}\,.
\]
An elementary computation then shows that $\scB^2-\scA\,\scC$ is negative if $p\in(2,2^*)$, with equality at $p=2^*=2\,(d+1)/(d-1)$. The following result is intended for the sphere $\S^{d-1}$.
\begin{corollary}\label{Cor:zeta} If $n>d\ge2$, $m=(n-1)/n$ and $p=2\,n/(n-2)$, then
\[
\zeta_{d-1,p}[\mathsf P]\ge(n-2)\,\frac{d-1}{n-1}\int_{\S^{d-1}}\rho^q\,|\nabla\mathsf P|^2\,\frac{d\omega}{|\S^{d-1}|}\,.
\]
\end{corollary}
\begin{proof} The result follows from $\scB(d-1,p)^2-\scA(d-1,p)\,\scC(d-1,p)<0$ for any $p\in(2,2^*)$ and the expression of $\lambda\big(d-1,2\,n/(n-2)\big)$. \end{proof}
 
\section{A family of weighted inequalities on the sphere}\label{Sec:Interp}

In this section, we consider the weighted inequalities~\eqref{Ineq:WII} and~\eqref{Ineq:WII-lambda} on~$\S^d$ and assume that for any $\lambda>0$, $\mu_{\alpha,n}(\lambda)$ denotes the optimal constant in~\eqref{Ineq:WII-lambda}. Notice that $\mu_{1,n}(\lambda)=\mu(\lambda)$ corresponds to the optimal constant in~\eqref{Ineq:GNS} with $\theta=1$, $d=1$ and $p=2^\star$, except that non-integer values of $n>1$ can also be considered: see~\cite{MR4548855} and references therein for detailed results if $d=1$, in which case~\eqref{Ineq:WII-lambda} is just the interpolation inequality corresponding to the $n$-ultrapsherical operator $\mathcal L_n$. From here on, in this section, we shall assume that $d\ge2$. Let $'$ and $\nabla$ denote the derivatives with respect to $z\in[-1,1]$ and $\omega\in\S^{d-1}$, $\Delta=\nabla\cdot\nabla$ be the Laplace-Beltrami operator on~$\S^{d-1}$ and $\LL v:=\DD\cdot\DD v$. We recall that $\DD v:=\big(\alpha\,\sqrt{1-z^2}\,v',\frac1{\sqrt{1-z^2}}\nabla v\big)$. The operator $\LL$ can also be written with $\mathcal L_n$~as
\be{L:alpha-n}
\LL v=\alpha^2\,\mathcal L_n\,v+\frac1{1-z^2}\,\Delta v\,,\quad\mathcal L_n\,v:=\big(1-z^2\big)\,v''-n\,z\,v'\,.
\ee
Inequalities~\eqref{Ineq:WII} and~\eqref{Ineq:WII-lambda} are new. The limit case in~\eqref{Ineq:WII} as $p\to2$ is also covered, in the sense that we obtain a weighted logarithmic Sobolev inequality
\[
\nrmSn{\DD u}2^2\ge\frac12\,\mathcal C_{\alpha,n}(2)\isns{\kern4pt|u|^2
\,\log\(\frac{|u|^2}{\nrmSn u2^2}\)}
\]
for some optimal constant $\mathcal C_{\alpha,n}(2)$, by passing to the limit as $p\to2$.

\subsection{Interpolation}\label{Sec:Interpolation}

In order to establish that $\mathcal C_{\alpha,n}(p)$ is positive in~\eqref{Ineq:WII}, we reduce the problem to the cases $p=1$ and $p=2^\star$. The following result is due to Lata\l a and Oleszkiewicz, see \cite[Lemma~1 and Corollary~1]{MR1796718} in the range $p\in(1,2)$. Here is a simple extension.
\begin{lemma}\label{Lem:LO} For any $n>d\ge2$ and any $u\in\mathrm L^2\cap\mathrm L^{2^\star}(\S^d)$, the function
\[
p\mapsto \frac p{p-2}\(\nrmSn up^2-\nrmSn u2^2\)
\]
(appropriately extended by continuity at $p=2$) is monotone nondecreasing on $[1,2^\star]$.
\end{lemma}
\begin{proof} The function
\[
f(t):=2\,t\,\log\(\kern6pt\isns{u^{1/t}}\)
\]
is convex because
\[
f'(t):=2\,\log\(\kern6pt\isns{u^{1/t}}\)-\frac2t\,\frac{\isns{\kern4pt u^{1/t}\,\log u}}{\isns{\kern4pt u^{1/t}}}
\]
and
\[
f''(t)=\frac2{t^3}\(\frac{\isns{\kern4pt u^{1/t}\,|\log u|^2}}{\isns{\kern4pt u^{1/t}}}-\frac{\(\kern6pt\isns{\kern4pt u^{1/t}\,\log u}\)^2}{\(\kern6pt\isns{\kern4pt u^{1/t}}\)^2}\)\ge0
\]
by the Cauchy-Schwarz inequality
\[
\(\kern6pt\isns{\kern4pt u^{1/t}\,\log u}\)^2\le\isns{\kern4pt u^{1/t}}\isns{\kern4pt u^{1/t}\,|\log u|^2}\,.
\]
As a consequence, $t\mapsto e^{f(t)}$ is a also convex function because
\[
\(e^f\)''=\(f''+|f'|^2\)e^f\,,
\]
and $t\mapsto g(t):=\frac{e^{f(t)}-e^{f(1/2)}}{t-1/2}$ is a monotone increasing function if either $t<1/2$ or $t>1/2$. By continuity, we can extend it for $t=1/2$ with
\[
g(1/2):=f'(1/2)\,e^{f(1/2)}=-\,2\isns{\kern4pt |u|^2\,\log\(\frac{|u|^2}{\isns{\kern4pt |u|^2}}\)}\,.
\]
Hence
\[
p\mapsto-\,g\big(\frac1p\big)=-\,\frac{e^{f\big(\frac1p\big)}-e^{f\big(\frac12\big)}}{\frac1p-\frac12}=\frac{2\,p}{p-2}\(\nrmSn up^2-\nrmSn u2^2\)
\]
is a monotone nondecreasing function, which completes the proof.
\end{proof}

We recall that
\[
\mathcal C_{\alpha,n}(p):=\inf_{u\in\mathrm H^1(\S^d,d\sigma_n)\setminus\R}\frac{(p-2)\,\nrmSn{\DD u}2^2}{\nrmSn up^2-\nrmSn u2^2}\,,
\]
where $\mathrm H^1(\S^d,d\sigma_n)\setminus\R$ is the set of non-constant functions in $\mathrm H^1(\S^d,d\sigma_n)$. 
\begin{corollary}\label{Cor:LO} Let $d\ge2$, $n\in(d,+\infty)$, $\alpha>0$, and assume that $p\in[1,2^\star]$. Then $p\mapsto\mathcal C_{\alpha,n}(p)/p$ is nonincreasing and we have the estimates
\be{Ineq:LO}
p\,\mathcal C_{\alpha,n}(1)\ge\mathcal C_{\alpha,n}(p)\ge\frac p{2^\star}\,\mathcal C_{\alpha,n}(2^\star)\,.
\ee
\end{corollary}
\begin{proof} We read from~Lemma~\ref{Lem:LO} that
\begin{align*}
\frac{\nrmSn{\DD u}2^2}{\nrmSn u2^2-\nrmSn u1^2}&\ge\frac{p-2}p\,\frac{\nrmSn{\DD u}2^2}{\nrmSn up^2-\nrmSn u2^2}\\
&\ge\frac{q-2}q\,\frac{\nrmSn{\DD u}2^2}{\nrmSn uq^2-\nrmSn u2^2}\\
&\ge\frac{2^\star-2}{2^\star}\,\frac{\nrmSn{\DD u}2^2}{\nrmSn u{2^\star}^2-\nrmSn u2^2}
\end{align*}
if $2^\star\ge q\ge p\ge1$ with $p\neq2$ and $q\neq2$. By taking infima, we learn that $p\mapsto\mathcal C_{\alpha,n}(p)/p$ is nonincreasing, which completes the result.\end{proof}

\subsection{The spectral gap inequality}\label{Sec:Spectral}

We consider the case $p=1$ and assume that $n>d\ge2$. Using the decomposition
\[
u_{k,\ell}(z,\omega)=f_{k,\ell}(z)\,\big(1-z^2\big)^{r_\ell/2}\,Y_\ell(\omega)\quad\mbox{with}\quad r_\ell:=\sqrt{\tfrac14\,(n-2)^2+\tfrac1{\alpha^2}\,\ell\,(\ell+d-2)}-\tfrac12\,(n-2)
\]
with $f_{k,\ell}(z)\:=y_{k,n+2\,r_\ell}$, based on the ultraspherical functions $y_{k,\mu}$ and the spherically harmonic functions $Y_\ell$ on $\S^{d-1}$, such that, respectively,
\[
\big(1-z^2\big)\,y_{k,\mu}''-\mu\,z\,y_{k,\mu}'+k\,(k+\mu-1)\,y_{k,\mu}=0\;\mbox{and}\;-\,\Delta_{\S^{d-1}}\,Y_\ell=\ell\,(\ell+d-2)\,Y_\ell
\]
for any $(k,\ell)\in\N^2$, we characterize the spectrum of $-\,\LL$ by reducing the eigenvalue equation
\[
\LL\,u_{k,\ell}+\lambda_{k,\ell}\,u_{k,\ell}=0
\]
to the identity
\be{lambda_kl}
\lambda_{k,\ell}=(k+r_\ell)\,(k+r_\ell+n-1)\,\alpha^2\quad\forall\,(k,\ell)\in\N^2\,.
\ee
\begin{proposition}\label{Prop:Spectrum} Assume that $d\ge2$ is an integer and $\alpha>0$, $n>d$ are two real numbers. The spectrum of $-\,\LL$ is given by
\[
\lambda_{k,\ell}=\(k\,(k+1)-\tfrac12\,(n-2)\)\alpha^2+\big(k+\tfrac12\big)\,\alpha\,\sqrt{\alpha^2\,(n-2)^2+4\,\ell\,(\ell+d-2)}+\ell\,(\ell+d-2)
\]
for any $(k,\ell)\in\N^2$. As a consequence, the kernel of $\LL$ is generated by the constant functions (corresponding to $k=\ell=0$) and the spectral gap $\lambda_\star:=\min\{\lambda_{1,0},\lambda_{0,1}\}$ is explicitly given by
\eqref{lambdastar}.\end{proposition}
\begin{proof} The expression of $\lambda_{k,\ell}$ follows from~\eqref{lambda_kl} and the definition of~$r_\ell$. As a special case,
\[
\lambda_{1,0}=n\,\alpha^2\;\mbox{and}\;\lambda_{0,1}=d-1+\tfrac\alpha2\(\sqrt{\alpha^2\,(n-2)^2+4\,(d-1)}-(n-2)\,\alpha\).
\]
follows from $r_0=0$ and $2\,\alpha\,r_1=\sqrt{\alpha^2\,(n-2)^2+4\,(d-1)}-(n-2)\,\alpha$. \end{proof}

The case $p=1$ in~\eqref{Ineq:WII} is now straightforward.
\begin{corollary}\label{Cor:lambdastar} With the notation~\eqref{lambdastar}, we have $\mathcal C_{\alpha,n}(1)=\lambda_\star$.\end{corollary}

\subsection{Symmetry breaking}\label{Sec:SymmetryBreaking}

\begin{corollary}\label{Cor:SymmetryBreaking} Let $d\ge2$, $n\in(d,+\infty)$ and $\alpha>0$. If $p\in[1,2^\star]$, then the optimal constant in~\eqref{Ineq:WII} is such that
\be{C:lambda}
\mathcal C_{\alpha,n}(p)\le\mathcal C_{\alpha,n}(1)=\lambda_\star
\ee
and, if $p>2$, the optimal constant in~\eqref{Ineq:WII-lambda} satisfies
\[
\mu_{\alpha,n}(\lambda)\le\lambda\quad\forall\,\lambda>0\,,\quad\mu_{\alpha,n}(\lambda)<\lambda\quad\mbox{if}\quad\lambda>\lambda_\star\,.
\]
Optimal functions for~\eqref{Ineq:WII-lambda} are not constant if $\lambda>\lambda_\star$. 
\end{corollary}
\begin{proof} Let us consider the \emph{deficit}
\[
\mathcal D_\lambda[u]:=\nrmSn{\DD u}2^2-\frac\lambda{p-2}\(\nrmSn up^2-\nrmSn u2^2\)
\]
and for any smooth function $\varphi$ on $\S^d$ such that $\isn\varphi=0$, let us consider
\[
\lim_{\varepsilon\to0}\varepsilon^{-2}\mathcal D_\lambda[1+\varepsilon\,\varphi]=-\isns{\varphi\,\LL\,\varphi}-\lambda\isns{|\varphi|^2}\,.
\]
With the choice $\varphi=u_{1,0}$ if $\lambda_\star=\lambda_{1,0}$ and $\varphi=u_{0,1}$ if $\lambda_\star=\lambda_{0,1}$, we obtain, for $\lambda>\lambda_\star,$
\[
\mathcal D_\lambda[1+\varepsilon\,\varphi]=\varepsilon^2\,(\lambda_\star-\lambda)\isns{|\varphi|^2}+o\(\varepsilon^2\)<0
\]
for $\varepsilon>0$ small enough. A straightforward consequence is the estimate~\eqref{C:lambda}, which is an improvement upon the upper bound in~\eqref{Ineq:LO}.\end{proof}
\subsection{The critical case and Caffarelli-Kohn-Nirenberg inequalities}\label{Sec:CKNsphere}

Let us prove that Inequality~\eqref{Ineq:CKN} can be reduced to~\eqref{Ineq:WII} in the critical case $p=2^\star=2\,n/(n-2)$, which is the key observation in view of Theorem~\ref{Thm3}.
\begin{lemma}\label{Lem:Equivalence} Assume that $d\ge2$, $n\in(d,+\infty)$ and $\alpha\in(0,\alpha_{\rm FS}]$. In the critical case $p=2^\star$, the optimal constants in Inequalities~\eqref{Ineq:CKN} and~\eqref{Ineq:WII} are related by
\[
\mathsf C_{a,b}=\frac{n-2}4\(\frac{Z_n}\alpha\)^\frac{p-2}p\mathcal C_{\alpha,n}(2^\star)\,.
\]
\end{lemma}
With $a_c=(d-2)/2$, using the change of variables
\[
v(x)=u\(|x|^{\alpha-1}\,x\)\quad\mbox{with}\quad\alpha=(1+a-b)\,\frac{a_c-a}{a_c-a+b}\,,
\]Inequality~\eqref{Ineq:CKN} becomes
\be{CKNn}
\ird{|\DDD u|^2\,|x|^{n-d}}\ge C_{\alpha,n}\(\kern6pt\ird{|u|^p\,|x|^{n-d}}\)^{2/p}
\ee
with $n=2\,p/(p-2)$, $C_{\alpha,n}=\alpha^{(p-2)/p}\,\mathsf C_{a,b}$, and, for any $x\in\R^d\setminus\{0\}$, $\DDD u=\nabla u +(\alpha-1)\,(\nabla u\cdot\omega)\,\omega$ where $\omega=x/|x|$. With $r=|x|$, we can also write $\DDD u$ in spherical coordinates $(r,\omega)$ as $\DDD u=\big(\alpha\,\partial_ru,\frac1r\nabla u\big)$ so that
\[
\irdmu{|\DDD w|^2}_0=-\irdmu{w\,\Delta_\alpha w}_0
\]
where $d\mu_0=|x|^{n-d}\,dx,$  $\Delta_\alpha w=\alpha^2\(\partial_r^2\,w+\frac{n-1}r\,\partial_rw\)+\frac1{r^2}\,\Delta w,$ and $\Delta$ is the Laplace-Beltrami operator on~$\S^{d-1}$ as in~\eqref{L:alpha-n}.
Let us consider the Aubin-Talenti function
\[
u_\star(x):=\(\frac2{1+|x|^2}\)^{(n-2)/2}\quad\forall\,x\in\R^d\,.
\]
It is an elementary computation to observe that
\[
-\,\Delta_\alpha u_\star=\frac{\alpha^2}4\,n\,(n-2)\,u_\star^{p-1}
\]
and, as a consequence,
\begin{align*}
\ird{|\DDD u|^2\,|x|^{n-d}}&=\ird{\left|\DDD w+w\,\frac{\DDD u_\star}{u_\star}\right|^2\,|u_\star|^2\,|x|^{n-d}}\\
&=\irdmu{|\DDD w|^2}_2-\irdmu{|w|^2\,\frac{\Delta_\alpha u_\star}{u_\star}}_2\\
&=\irdmu{|\DDD w|^2\,}_2+\frac{\alpha^2}4\,n\,(n-2)\irdmu{|w|^2}_p
\end{align*}
if $w=u/u_\star$ and $d\mu_q(x):=|u_\star(x)|^q\,|x|^{n-d}\,dx$. 
Hence Inequality~\eqref{CKNn} can be rewritten as
\be{CKN:sphere}
\irdmu{|\DDD w|^2}_2+\frac14\,\alpha^2\,n\,(n-2)\irdmu{|w|^2}_p\ge C_{\alpha,n}\(\kern6pt\irdmu{|w|^p}_p\)^\frac2p.
\ee
On the unit sphere $\S^d\subset\R^{d+1}$, using the coordinates $\zeta=(\xi_1,\xi_2,\ldots\xi_d,z)$ such that
\[
\xi_j=\frac{2\,x_j}{1+|x|^2}\quad\mbox{and}\quad z=\frac{1-|x|^2}{1+|x|^2}
\]
and the change of coordinates $w(x)=f(\zeta)$ corresponding to the inverse stereographic projection, we rewrite~\eqref{CKN:sphere} as
\be{CKNs}
\isn{\(\alpha^2\,\big(1-z^2\big)\,|f'|^2+\frac1{1-z^2}\,|\nabla_\omega f|^2\)}+\frac14\,\alpha^2\,n\,(n-2)\isn{|f|^2}\\\ge\mathcal K_{\alpha,n}\(\kern6pt\isn{|f|^p}\)^\frac2p
\ee
with $d\sigma_n=Z_n^{-1}\,\big(1-z^2\big)^{(n-2)/2}\,dz\,d\omega$ where $\omega\in\S^{d-1}$ is such that $\omega_j=\xi_j/\sqrt{1-z^2}$, $Z_n$ denotes the normalization constant so that $d\sigma_n$ is a probability measure and $\mathcal K_{\alpha,n}=Z_n^{-(p-2)/p}\,C_{\alpha,n}$. In~\eqref{CKNs}, $f'$ is the $z$-derivative of $f$. If $f$ is a function which depends only on $z$, we learn from~\cite{MR4548855} that
\[
\isn{\big(1-z^2\big)\,|f'|^2}+\frac14\,n\,(n-2)\isn{|f|^2}\ge\frac14\,n\,(n-2)\(\kern6pt\isn{|f|^p}\)^\frac2p
\]
with $p=2\,n/(n-2)$ as a consequence of the \emph{carr\'e du champ} method applied to the $n$-ultraspherical operator (see~\cite{MR1132767} for a proof).

\subsection{Conclusion}\label{Sec:Proof2}

\begin{proof}[Proof of Theorem~\ref{Thm2}] The result follows from Corollary~\ref{Cor:LO}, Corollary~\ref{Cor:lambdastar}, Corollary~\ref{Cor:SymmetryBreaking} and Lemma~\ref{Lem:Equivalence}. \end{proof}

\section{The optimal symmetry range in the critical Caffarelli-Kohn-Nirenberg case}\label{Sec:CKN}

In this section, except for integer values of $n$, we give a \emph{formal} proof of symmetry of the optimal functions for~\eqref{Ineq:WII} by the \emph{carr\'e du champ} method using an \emph{ad hoc} parabolic flow, which by the transformations of Section~\ref{Sec:CKNsphere} gives a parabolic proof of the symmetry result in~\eqref{Ineq:CKN}. Computations are done at formal level in Sections~\ref{Sec:adapted} and~\ref{Sec:critical}. However, the computations can be fully justified for integer values of $n$.

\subsection{An adapted \emph{carr\'e du champ} method}\label{Sec:adapted}

In order to complete the proof of Theorem~\ref{Thm2}, one has to prove that the inequality in~\eqref{C:lambda} is in fact an equality. This is the purpose of this section. We consider a function~$v$ and the corresponding \emph{pressure variable}~$\mathsf P$ such that
\be{P}
v=u^p\quad\mbox{and}\quad\mathsf P=\frac m{1-m}\,v^{m-1}
\ee
for some parameters $p\in(2,+\infty)$ if $d=1$, $2$ and $p\in(2,2^*]$ with $2^*=2\,d/(d-2)$ if $d\ge3$, and $n\le2\,p/(p-2)$ or, equivalently, $p\le2\,n/(n-2)$. Let us assume that $v$ solves
\be{eq:CKN}
\frac{\partial v}{\partial t}=\LLL v^m=-\,\DD\cdot(v\,\DD\mathsf P)\,.
\ee
Here the exponent $m>0$ is chosen in the range $m\in\big[m_-(n,p),m_+(n,p)\big]$ with $m_\pm$ given by~\eqref{mpm}. We read from~\eqref{P} and~\eqref{eq:CKN} that $\mathsf P$ solves
\[
\frac{\partial\mathsf P}{\partial t}=(1-m)\,\mathsf P\,\LLL\mathsf P-|\DD\mathsf P|^2\,.
\]
An elementary computation shows that
\be{dtu}
\frac d{dt}\isn{|u|^2}=\frac d{dt}\isn{|v|^\frac2p}=2\,\frac{p-2}{m\,p^2}\isn{v^q\,|\DD\mathsf P|^2}
\ee
where $q=\frac2p+1-m$ as in~\eqref{eq:q}. Let us compute the evolution of
\[
\isn{|\DD\,u|^2}=\frac1{m^2\,p^2}\isn{v^{q+1-m}\,|\DD\mathsf P|^2}\,.
\]
By analogy with~\eqref{Kd}, let us define
\be{KPsub}
\mathbf K[\mathsf P]:=\big(m-\tfrac1p\big)\,\LLL\(|\DD\mathsf P|^2\)-2\,\big(\tfrac1p+1-m\big)\,\DD\mathsf P\cdot\DD(\LLL\mathsf P)-(1-m)\,(\LLL\mathsf P)^2+q\,\Gamma(m,p)\,\frac{|\DD\mathsf P|^4}{\mathsf P^2}
\ee
with
\be{Gamma(m,p)}
\Gamma(m,p):=\frac{\big(1+(1-m)\,p\big)\,\big(2+(1-2\,m)\,p\big)}{(1-m)^2\,p^2}\,.
\ee
\begin{lemma}\label{Lem:Ksub} With the above notation, the solution of~\eqref{P}-\eqref{eq:CKN} is such that
\[
\frac12\,m\,p^2\,\frac d{dt}\(\nrmSn{\DD u}2^2+\frac\lambda{p-2}\,\nrmSn u2^2\)=-\,\frac1q\isn{v^q\,\mathbf K[\mathsf P]}+\lambda\isn{v^q\,|\DD\mathsf P|^2}\,.
\]
\end{lemma}
\begin{proof} The core of the \emph{carr\'e du champ} method is the computation of $\frac d{dt}\isn{|\DD\,u|^2}$, which goes as follows:
\begin{align*}
\frac d{dt}\isn{v^{q+1-m}\,|\DD\mathsf P|^2}&=(q+1-m)\isn{v^{q-m}\,\frac{\partial v}{\partial t}\,|\DD\mathsf P|^2}-2\isn{\DD\cdot\(v^{q+1-m}\,\DD\mathsf P\)\frac{\partial\mathsf P}{\partial t}}\\
&=-\,(q+1-m)\isn{v^{q-m}\,\DD\cdot(v\,\DD\mathsf P)\,|\DD\mathsf P|^2}\\
&\hspace*{2cm}-\,2\isn{\DD\cdot\(v^{q+1-m}\,\DD\mathsf P\)\((1-m)\,\mathsf P\,\LLL\mathsf P-|\DD\mathsf P|^2\)}\\
&=\,-\,(q-1-m)\isn{\DD\cdot\(v^{q+1-m}\,\DD\mathsf P\)|\DD\mathsf P|^2}\\
&\hspace*{2cm}-2\,(1-m)\isn{\DD\cdot\(v^{q+1-m}\,\DD\mathsf P\)\mathsf P\,\LLL\mathsf P}\\
&\hspace*{2cm}-\,m\,(q+1-m)\,\frac{q-m}{(1-m)^2}\isn{v^q\,\frac{|\DD\mathsf P|^4}{\mathsf P^2}}
\end{align*}
using
\begin{align*}
\DD\cdot\(v^{q+1-m}\,\DD\mathsf P\)=&\,v^{q-m}\,\DD\cdot(v\,\DD\mathsf P)+(q-m)\,v^{q-m}\,\DD\,v\cdot\DD\mathsf P\\
=&\,v^{q-m}\,\DD\cdot(v\,\DD\mathsf P)-\frac{q-m}{1-m}\,v^{q+1-m}\,\frac{|\DD\mathsf P|^2}{\mathsf P}\\
=&\,v^{q-m}\,\DD\cdot(v\,\DD\mathsf P)-m\,\frac{q-m}{(1-m)^2}\,v^q\,\frac{|\DD\mathsf P|^2}{\mathsf P^2}\,.
\end{align*}
Using the identity
\[
v^{q+1-m}\,\DD\mathsf P=-\,\frac mq\,\DD v^q\,,
\]
we obtain
\begin{align*}
&\frac d{dt}\isns{v^{q+1-m}\,|\DD\mathsf P|^2}+m\,(q+1-m)\,\frac{q-m}{(1-m)^2}\isns{v^q\,\frac{|\DD\mathsf P|^4}{\mathsf P^2}}\\
&=(q-1-m)\,\frac mq\isns{\LLL\(v^q\)|\DD\mathsf P|^2}+2\,(1-m)\,\frac mq\isns{\LLL\(v^q\)\mathsf P\,\LLL\mathsf P}\,.
\end{align*}
Various integrations by parts show that
\[
\isns{\LLL(v^q)\,|\DD\mathsf P|^2}=-\isns{\DD\,(v^q)\cdot\DD\(|\DD\mathsf P|^2\)}=\isns{v^q\,\LLL\(|\DD\mathsf P|^2\)}\,,
\]
and
\begin{align*}
\isd{\LLL\(v^q\)\mathsf P\,\LLL\mathsf P}&=-\isns{\DD\,(v^q)\cdot\(\DD\mathsf P\,\LLL\mathsf P+\mathsf P\,\DD\LLL\mathsf P\)}\\
&=\isn{v^q\,(\LLL\mathsf P)^2}+\isn{v^q\,\DD\mathsf P\,\cdot\DD(\LLL\mathsf P)}-\isn{\DD(v^q)\cdot\mathsf P\,\DD(\LLL\mathsf P)}\\
&=\isn{v^q\,(\LLL\mathsf P)^2}+\frac{q+1-m}{1-m}\isn{v^q\,\DD\mathsf P\,\cdot\DD(\LLL\mathsf P)}
\end{align*}
using
\[
\DD(v^q)\cdot\mathsf P=-\,\frac q{1-m}\,v^q\,\DD \mathsf P\,.
\]
Altogether, we obtain
\begin{align*}
&\frac d{dt}\isn{v^{q+1-m}\,|\DD\mathsf P|^2}+m\,(q+1-m)\,\frac{q-m}{(1-m)^2}\isns{v^q\,\frac{|\DD\mathsf P|^4}{\mathsf P^2}}\\
=&\,\frac mq\int_{\S^d}v^q\,\Big((q-1-m)\,\LLL\(|\DD\mathsf P|^2\)+2\,(q+1-m)\,\DD\mathsf P\cdot\DD(\LLL\mathsf P)+2\,(1-m)\,(\LLL\mathsf P)^2\Big)\,d\sigma_n\,.
\end{align*}
Taking~\eqref{dtu} into account completes the proof.
\end{proof}

\subsection{The critical case}\label{Sec:critical}

Notice that $\Gamma(m,p)$, as defined in~\eqref{Gamma(m,p)}, is nonnegative if $q\ge m$, \emph{i.e.}, $m\le(p+2)/(2\,p)$. Let us assume
\be{Choice:critical}
m=\frac{p+2}{2\,p}=\frac{n-1}n=q
\ee
because, with this choice, we have $\Gamma(m,p)=0$, $m-\tfrac1p=\tfrac12$, $2\,\big(\tfrac1p+1-m\big)=1$ and, as a consequence,
\[
\mathbf K[\mathsf P]=\frac12\,\LLL\(|\DD\mathsf P|^2\)-\DD\mathsf P\cdot\DD(\LLL\mathsf P)-\frac1n\,(\LLL\mathsf P)^2\,.
\]
\begin{proposition}\label{Prop:Ksub} With $m$ given by~\eqref{Choice:critical}, any $C^2$ function $\mathsf P$ satisfies
\begin{align*}
\mathbf K[\mathsf P]=&\,m\,\left|\,\alpha^2\,\big(1-z^2\big)\,\mathsf P''-\frac{\Delta\mathsf P}{(n-1)\,\big(1-z^2\big)}\,\right|^2\\
&+\,2\,\alpha^2\,\left|\,\nabla\mathsf P'+\frac{z\,\nabla\mathsf P}{1-z^2}\,\right|^2+\alpha^2\,(n-1)\,|\DD\mathsf P|^2\\
&+\frac1{(1-z^2)^2}\!\(\frac12\,\Delta(|\nabla\mathsf P|^2)\!-\!\nabla\mathsf P\cdot\nabla\Delta\mathsf P\!-\!\frac{(\Delta\mathsf P)^2}{n-1}\!-\!(n-2)\,\alpha^2\,|\nabla\mathsf P|^2\!\).
\end{align*}
\end{proposition}
\begin{proof} Let us compute each term in $\mathbf K[\mathsf P]$. The first one is
\begin{align*}
\frac12\,\LLL|\DD\mathsf P|^2=&\,\frac12\,\alpha^2\,\big(1-z^2\big)\(\alpha^2\,\big(1-z^2\big)\,|\mathsf P'|^2+\frac{|\nabla\mathsf P|^2}{1-z^2}\)''\\
&\,-\,\frac12\,\alpha^2\,n\,z\(\alpha^2\,\big(1-z^2\big)\,|\mathsf P'|^2+\frac{|\nabla\mathsf P|^2}{1-z^2}\)'\\
&\,+\,\frac12\,\frac1{1-z^2}\,\Delta\(\alpha^2\,\big(1-z^2\big)\,|\mathsf P'|^2+\frac{|\nabla\mathsf P|^2}{1-z^2}\),\\
\end{align*}
which can be expanded as
\begin{align*}
&\frac12\,\alpha^2\,\big(1-z^2\big)\Bigg(\kern-4pt-\,2\,\alpha^2\,|\mathsf P'|^2-8\,z\,\alpha^2\,\mathsf P'\,\mathsf P''+2\,\alpha^2\,\big(1-z^2\big)\,|\mathsf P''|^2\\
&\hspace*{2.5cm}+2\,\alpha^2\,\big(1-z^2\big)\,\mathsf P'\,\mathsf P'''+2\,\frac{\nabla\mathsf P''\cdot\nabla\mathsf P}{1-z^2}+2\,\frac{|\nabla\mathsf P'|^2}{1-z^2}\\
&\hspace*{3.5cm}+8\,z\,\frac{\nabla\mathsf P'\cdot\nabla\mathsf P}{\big(1-z^2\big)^2}+2\,\frac{|\nabla\mathsf P|^2}{\big(1-z^2\big)^2}+8\,\frac{z^2\,|\nabla\mathsf P|^2}{\big(1-z^2\big)^3}\Bigg)\\
&-\,\frac12\,\alpha^2\,n\,z\Bigg(\kern-4pt-\,2\,z\,\alpha^2\,|\mathsf P'|^2+2\,\alpha^2\,\big(1-z^2\big)\,\mathsf P'\,\mathsf P''+2\,\frac{\nabla\mathsf P'\cdot\nabla\mathsf P}{1-z^2}+2\,\frac{z\,|\nabla\mathsf P|^2}{\big(1-z^2\big)^2}\Bigg)\\
&+\,\frac1{1-z^2}\(\alpha^2\,\big(1-z^2\big)\,|\nabla\mathsf P'|^2+\alpha^2\,\big(1-z^2\big)\,\mathsf P'\,\Delta\mathsf P'+\frac{\Delta(|\nabla\mathsf P|^2)}{2\,\big(1-z^2\big)}\).
\end{align*}
Next we obtain
\begin{align*}
-\,\DD\mathsf{P\cdot}\DD\LLL\mathsf P=&-\,\alpha^2\,\big(1-z^2\big)\,\mathsf P'\(\alpha^2\,\big(1-z^2\big)\,\mathsf P''-\alpha^2\,n\,z\,\mathsf P'+\frac{\Delta\mathsf P}{1-z^2}\)'\\
&-\,\frac1{1-z^2}\,\nabla\mathsf P\cdot\nabla\(\alpha^2\,\big(1-z^2\big)\,\mathsf P''-\alpha^2\,n\,z\,\mathsf P'+\frac{\Delta\mathsf P}{1-z^2}\)
\end{align*}
which can be expanded as
\begin{align*}
&-\,\alpha^2\,\big(1-z^2\big)\,\mathsf P'\Bigg(\kern-4pt-\,2\,z\,\alpha^2\,\mathsf P''+\alpha^2\,\big(1-z^2\big)\,\mathsf P'''-\alpha^2\,n\,\mathsf P'-\alpha^2\,n\,z\,\mathsf P''+\frac1{1-z^2}\,\Delta\mathsf P'+\frac{2\,z}{\big(1-z^2\big)^2}\,\Delta\mathsf P\Bigg)\\
&-\,\frac1{1-z^2}\(\alpha^2\,\big(1-z^2\big)\,\nabla\mathsf P\cdot\nabla\mathsf P''-\alpha^2\,n\,z\,\nabla\mathsf P\cdot\nabla\mathsf P'+\frac1{1-z^2}\,\nabla\mathsf P\cdot\nabla\Delta\mathsf P\).
\end{align*}
The last term is
\[
-\frac1n(\LLL\mathsf P)^2=\,-\frac1n\(\alpha^2\,\big(1-z^2\big)\,\mathsf P''-\alpha^2\,n\,z\,\mathsf P'+\frac{\Delta\mathsf P}{1-z^2}\)^2\,.
\]
which can be expanded as
\begin{align*}
&-\,\frac1n\(\alpha^4\,\big(1-z^2\big)^2\,|\mathsf P''|^2+\alpha^4\,n^2\,z^2|\mathsf P'|^2+\frac{(\Delta\mathsf P)^2}{\big(1-z^2\big)^2}\right.\\
&\hspace*{1.5cm}\left.-\,2\,\alpha^4\,n\,z\,\big(1-z^2\big)\,\mathsf P'\,\mathsf P''+2\,\alpha^2\,\mathsf P''\,\Delta\mathsf P-2\,\frac{\alpha^2\,n\,z}{1-z^2}\,\mathsf P'\,\Delta\mathsf P\).
\end{align*}

Collecting terms and using $|\DD\mathsf P|^2=\alpha^2\,\big(1-z^2\big)\,|\mathsf P'|^2+\big(1-z^2\big)^{-1}\,|\nabla\mathsf P|^2$ completes the proof.
\end{proof}

\begin{corollary}\label{Cor:Ksub} With $m$ given by~\eqref{Choice:critical} and $\alpha_{\rm FS}^2=(d-1)/(n-1)$, the solution of~\eqref{P}-\eqref{eq:CKN} is such that
\begin{align*}
-\,&\frac12\,m\,p^2\,\frac d{dt}\(\nrmSn{\DD u}2^2+\frac\lambda{p-2}\,\nrmSn u2^2\)\\
&\ge\isn{v^m\,\left|\,\alpha^2\,\big(1-z^2\big)\,\mathsf P''-\frac{\Delta\mathsf P}{(n-1)\,\big(1-z^2\big)}\,\right|^2}\\
&\quad+\,\frac{2\,\alpha^2}m\isn{v^m\,\left|\,\nabla\mathsf P'+\frac{z\,\nabla\mathsf P}{1-z^2}\,\right|^2}+\(n\,\alpha^2-\lambda\)\isn{v^m\,|\DD\mathsf P|^2}\\
&\quad+(n-2)\(\alpha_{\rm FS}^2-\alpha^2\)\isn{v^m\,\frac{|\nabla\mathsf P|^2}{\big(1-z^2\big)^2}}\,.
\end{align*}
\end{corollary}
\begin{proof} We read from Corollary~\ref{Cor:zeta}
\begin{multline*}
\isn{\frac{v^m}{\big(1-z^2\big)^2}\!\(\frac12\,\Delta(|\nabla\mathsf P|^2)\!-\!\nabla\mathsf P\cdot\nabla\Delta\mathsf P\!-\!\frac{(\Delta\mathsf P)^2}{n-1}\!-\!(n-2)\,\alpha^2\,|\nabla\mathsf P|^2\!\)}\\
\ge\frac{n-2}m\(\alpha_{\rm FS}^2-\alpha^2\)\isn{v^m\,\frac{|\nabla\mathsf P|^2}{\big(1-z^2\big)^2}}\,.
\end{multline*}
This concludes the proof using $\alpha^2\,(n-1)/q=n\,\alpha^2=\lambda_{1,0}$.
\end{proof}
\begin{remark} In the critical case $p=2\,n/(n-2)$, there are non-constant optimal functions for~\eqref{Ineq:WII}, depending on $z$ only, exactly as in Sobolev's inequality, \emph{cf.}, \cite{MR3640894}. For such solutions, we have $\mathbf K[\mathsf P]=\alpha^2\,(n-1)\,|\DD\mathsf P|^2$.
\end{remark}

The computations of Sections~\ref{Sec:adapted} and~\ref{Sec:critical} are formal if $n\in\R\setminus\N$. For integer values, these computations can be reinterpreted as computations on the $n$-dimensional sphere and justified by easy density arguments as in the case of Section~\ref{Sec:Gamma2}. Arguing as in~Propositions~\ref{Prop:ExpDecayFisher1} and~\ref{Prop:ExpDecayFisher} completes the proof of symmetry in Theorem~\ref{Thm3} if $\alpha\le\alpha_{\rm FS}$.

\bigskip\begin{center}\rule{2cm}{0.5pt}\end{center}\medskip
\appendix\section{Classical nonlinear computations}\label{Appendix:beta}

For comparison with computations based on the pressure variable of Section~\ref{Sec:Gamma2}, let us briefly explain how the \emph{carr\'e du champ} method is usually implemented~\cite{1991,MR3177759,MR3229793} using a parameter $\beta$ related to $m>0$ by
\[
m=1+\frac2p\(\frac1\beta-1\).
\]
In the parabolic evolution setting, one has to consider the nonlinear diffusion equation
\be{Eqn:FDED}
\frac{\partial v}{\partial t}=v^{2-2\beta}\(\Delta v+\big(\beta\,(p-2)+1\big)\,\frac{|\nabla v|^2}v\).
\ee
The function $\rho(t,x)=\big(v(m\,t,x)\big)^{\beta\,p}$ solves~\eqref{FDE} and as a consequence, it is clear that
\[
\frac d{dt}\isd{v^{\beta\,p}}=\frac d{dt}\isd\rho=0\,.
\]
Let $d\ge2$, $p\ge1$ if $d=2$, $m>0$ and $p\in[1,2^*]$ if $d\ge3$. We also exclude the cases $p=6$ if $d=3$ and $p=3$ if $d=4$. Any smooth positive solution of~\eqref{Eqn:FDED} is such that
\[
\frac d{dt}\isd{v^{2\,\beta}}=2\,\beta^2\,(p-2)\isd{|\nabla v|^2}\,.
\]
Lengthy computations similar to the computations of Section~\ref{Sec:Gamma2} show that
\begin{multline*}
-\,\frac1{2\,\beta^2}\,\frac d{dt}\isd{\big|\nabla v^\beta\big|^2}\\
=\isd{\(\Delta v+\big(\beta\,(p-2)+1\big)\,\frac{|\nabla v|^2}v\)\(\Delta v+(\beta-1)\,\frac{|\nabla v|^2}v\)}\\
\ge d\isd{|\nabla v|^2}+\gamma(m,p)\,\frac{d-1}d\,\frac{4\,p^2\,(1-m)^2}{(p\,(m-1)+2)^2}\isd{\frac{|\nabla v|^4}{v^2}}
\end{multline*}
where $\gamma(m,p)$ given by~\eqref{gamma} is nonnegative if and only if $m_-\le m\le m_+$, with $m_\pm$ defined as above by~\eqref{mpm}. The cases $p=6$ if $d=3$ and $p=3$ if $d=4$ can still be covered using an approximation: see for instance~\cite{MR3640894}. In the pressure variable setting, no such discussion is needed. In dimension $d=1$, we have a similar result with $m=\beta=1$, except that one can use the Poincar\'e inequality on the circle~$\S^1$ (see~\cite[Section~5.3]{MR3570296}), which simplifies the computations.
\section{Three special cases}

We recall that $q=2/p+1-m$ is given by~\eqref{eq:q} and
\[
\mathbf K[\mathsf P]=\big(m-\tfrac1p\big)\,\mathbf L\(|\mathbf D\mathsf P|^2\)-2\,\big(\tfrac1p+1-m\big)\,\mathbf D\mathsf P\cdot\mathbf D(\mathbf L\mathsf P)-(1-m)\,(\mathbf L\mathsf P)^2\,.
\]
For sake of comparison with existing results in the literature, we compute $\mathbf K[\mathsf P]$ if one of the following conditions is satisfied:
\begin{enumerate}
\item $\mathsf P$ does not depend on $z$ (purely angular case),
\item $\mathsf P$ does not depend on $\omega$ (ultraspherical case),
\item $n=d+1$ and $\alpha=1$ (standard case of the sphere).
\end{enumerate}

\subsection{The purely angular case}

Let us assume that $v$ does not depend on $z$. With the notation of Section~\ref{Sec:Gamma2}, we obtain the following result.
\begin{proposition}\label{Prop:K1} If $v$ and $\mathsf P$ depend only on $\omega$, then we have
\[
\isn{v^q\,\mathbf K[\mathsf P]}+\frac12\,m\,p^2\,q\,\Gamma(m,p)\isn{v^q\,\frac{|\mathbf D\mathsf P|^4}{\mathsf P^2}}=\isn{\frac{v^q}{\big(1-z^2\big)^2}\,\mathsf K_{d-1}[\mathsf P]}
\]
where $\Gamma(m,p)$ is defined by~\eqref{Gamma(m,p)} and, with $q$ given by~\eqref{eq:q},
\[
\mathsf K_{d-1}[\mathsf P]=\big(m-\tfrac1p\big)\,\Delta(|\nabla\mathsf P|^2)-2\,\big(\tfrac1p+1-m\big)\,\nabla\mathsf P\cdot\nabla\Delta\mathsf P-(1-m)\,(\Delta\mathsf P)^2+\frac{m\,p}2\,\big(2+(1-m)\,p\big)\,\Gamma(m,p)\,\frac{|\nabla\mathsf P|^4}{\mathsf P^2}\,.
\]
\end{proposition}
\begin{proof} The computation of
\begin{multline*}
\isn{\frac{v^q}{\big(1-z^2\big)^2}\,\mathsf K_{d-1}[\mathsf P]}=\isn{\frac{v^q}{\big(1-z^2\big)^2}\(a\,\|\mathrm L\mathsf P\|^2-2\,b\,\mathrm L\mathsf P:\mathrm M\mathsf P+c\,\|\mathrm M\mathsf P\|^2\)}\\
+a\,(d-2)\isn{\frac{v^q}{\big(1-z^2\big)^2}\,|\nabla\mathsf P|^2}
\end{multline*}
relies on computations which are analogous to those of Section~\ref{Sec:Elimination} (see for instance~\cite{MR3229793} for details), with
\[
a=\frac{d-2}{d-1}\,q\,,\quad b=\frac{d\,\big((1+m)\,p-4\big)+(m-5)\,p+2}{(d+1)\,(1-m)\,p}\,,\quad c=\frac{\big(2\,(d-1)-p\,(d-3)\big)\,\big(1+\,(1-m)\,p\big)}{(d+1)\,(1-m)^2\,p^2}\,.
\]
\end{proof}

\subsection{The ultraspherical case}

Let us assume that $v$ and $\mathsf P$ depend only on $z$ so that we can take $\alpha=1$ with no loss of generality, $\mathbf L$ is the ultraspherical operator
\[
u\mapsto\mathcal Lu:=\big(1-z^2\big)\,u''-n\,z\,u'
\]
and $|\mathbf D\mathsf P|^2=\big(1-z^2\big)\,|\mathsf P'|^2$. In that case, we have
\begin{align*}
&\mathbf L|\mathbf D\mathsf P|^2=\mathcal L\(\big(1-z^2\big)\,|\mathsf P'|^2\)\,,\\
&\mathbf D\mathsf P\cdot\mathbf D\mathbf L\mathsf P=\big(1-z^2\big)\,\mathsf P'\(\big(1-z^2\big)\,\mathsf P''-n\,z\,\mathsf P'\)'\,,\\
&(\mathbf L\mathsf P)^2=\(\big(1-z^2\big)\,\mathsf P''-n\,z\,\mathsf P'\)^2\,.
\end{align*}
We recall that, according to ~\eqref{KPsub},
\[
\mathbf K[\mathsf P]:=\big(m-\tfrac1p\big)\,\mathbf L\(|\mathbf D\mathsf P|^2\)-2\,\big(\tfrac1p+1-m\big)\,\mathbf D\mathsf P\cdot\mathbf D(\mathbf L\mathsf P)-(1-m)\,(\mathbf L\mathsf P)^2\,+q\,\Gamma(m,p)\,\frac{|\mathbf D\mathsf P|^4}{\mathsf P^2}.
\]
\begin{proposition}\label{Prop:K0} With the above notation, if $v$ and $\mathsf P$ depend only on $z$, then we have
\[
\isn{\(\mathbf K[\mathsf P]-n\,q\,|\mathsf P'|^2\,\big(1-z^2\big)\)v^q}=q\isn{\(
|\mathsf P''|^2-2\,\mathsf B\,\mathsf P''\,\frac{|\mathsf P'|^2}{\mathsf P}+\mathsf C\,\frac{|\mathsf P'|^4}{\mathsf P^2}\)v^q\,\big(1-z^2\big)^2}
\]
with
\[
\mathsf A:=\frac12-\frac1{p\,(1-m)}\,,\quad\mathsf B:=\mathsf b\,\mathsf A+1-\mathsf A\,,\quad\mathsf C:=\mathsf c\,\mathsf A^2+(1-\mathsf A)\,(2\,\mathsf b\,\mathsf A+1-\mathsf A)\,,
\]
\[
\mathsf b=\frac{2\,(n-1)\,(p-1)}{(n+2)\,\big(2-(1-m)\,p\big)}\quad\mbox{and}\quad\mathsf c=\frac{n\,\(4\,(p-1)-(1-m)^2\,p^2\)-2\,(1-m)\,p\,\big(2-(1+m)\,p\big)}{(n+2)\,\big(2-(1-m)\,p\big)^2}\,.
\]
As a consequence, we have
\be{Ultra:coercivity}
\isn{v^q\,\mathbf K[\mathsf P]}\ge nq\isn{|\mathsf P'|^2\,v^q\,\big(1-z^2\big)}
\ee
if $m>0$ and $m_-(n,p)\le m\le m_+(n,p)$ with $m_\pm$ defined by~\eqref{mpm}.
\end{proposition}
\begin{proof} We learn from~\cite[Section~2.3]{MR4548855} that
\begin{align*}
-\frac 1{2\,m\,\beta^2}\,&\frac d{dt}\isn{\(\big(1-z^2\big)\,\big|(U^\beta)'\big|^2+\frac\Lambda{p-2}\,\(U^{2\beta}-\overline U^{2\beta}\)\)}\\
&=\isn{|U''|^2\,\big(1-z^2\big)^2}-2\,\frac{n-1}{n+2}\,(\kappa+\beta-1)\isn{U''\,\frac{|U'|^2}U\,\big(1-z^2\big)^2}\\
&\quad+\left[\kappa\,(\beta-1)+\,\frac n{n+2}\,(\kappa+\beta-1)\right]\isn{\frac{|U'|^4}{U^2}\,\big(1-z^2\big)^2}+(n-\Lambda)\isn{|U'|^2\,\big(1-z^2\big)}\\
&=\isn{\(\mathsf a\,|U''|^2-2\,\mathsf b\,U''\,\frac{|U'|^2}U+\mathsf c\,\frac{|U'|^4}{U^2}\)\big(1-z^2\big)^2}+(n-\Lambda)\isn{|U'|^2\,\big(1-z^2\big)}
\end{align*}
with
\[
\mathsf a=1\,,\quad\mathsf b=\frac{n-1}{n+2}\,(\kappa+\beta-1)\quad\mbox{and}\quad\mathsf  c=\kappa\,(\beta-1)+\,\frac n{n+2}\,(\kappa+\beta-1)\,,
\]
if we assume that $U$ is given by $U^2=v^{q+2(m-1)}$ and solves
\[
\frac{\partial U}{\partial t}=m\,U^{2-2\beta}\(\mathcal L U+\kappa\,\frac{|U'|^2}U\,\big(1-z^2\big)\)
\]
with $\beta$ and $\kappa$ such that
\[
m=1+\frac2p\(\frac1\beta-1\)\quad\mbox{and}\quad\kappa=\beta\,(p-2)+1\,.
\]
Here $q=2/p+1-m$ is given by~\eqref{eq:q} and $v$ solves
\[
\frac{\partial v}{\partial t}=\mathcal Lv^m\,.
\]
With these notations, one can check that $U^\beta=u=v^{1/p}$ and we have
\[
U^2=\(\frac{1-m}m\)^2\,v^q\,\mathsf P^2\,,
\]
\[
\frac{U'}U=\(\frac1p+\frac{m-1}2\)\frac{v'}v=\mathsf A\,\frac{\mathsf P'}{\mathsf P}\quad\mbox{and}\quad\frac{U''}U=\mathsf A\,\frac{\mathsf P''}{\mathsf P}-\mathsf A\,(1-\mathsf A)\,\frac{|\mathsf P'|^2}{\mathsf P^2}\,.
\]
Hence
\[
\mathsf a\,|U''|^2-2\,\mathsf b\,U''\,\frac{|U'|^2}U+\mathsf c\,\frac{|U'|^4}{U^2}\\
=\mathsf A^2\(\frac{1-m}m\)^2\,v^q\,\(|\mathsf P''|^2-2\mathsf B\,\mathsf P''\,\frac{|\mathsf P'|^2}{\mathsf P}+\mathsf C\,\frac{|\mathsf P'|^4}{\mathsf P^2}\)
\]
and, with $\Lambda=n$, $U^\beta=u$, and $\overline U^\beta=\(\kern6pt\isn{|u|^p}\)^{1/p}$,
\begin{multline*}
-\,\frac d{dt}\Bigg[\kern6pt\isn{\Big(\big(1-z^2\big)\,|u'|^2+\frac n{p-2}\,|u|^2\Big)}-\frac n{p-2}\,\Big(\kern6pt\isn{|u|^p}\Big)^{2/p}\Bigg]\\
=\frac2{m\,p^2}\isn{\(|\mathsf P''|^2-2\,\mathsf B\,\mathsf P''\,\frac{|\mathsf P'|^2}{\mathsf P}+\mathsf C \,\frac{|\mathsf P'|^4}{\mathsf P^2}\)v^q\,\big(1-z^2\big)^2}
\end{multline*}
using the identity $(1-m)^2\,p^2\,\beta^2\,\mathsf A^2=1$. Identifying the above computation with the computation in the proof of Proposition~\ref{Prop:Gamma2} , we learn that the above right-hand side is
\[
\frac2{m\,p^2}\(
\frac1q\isn{v^q\,\mathbf K[\mathsf P]}-n\isn{v^q\,|\mathbf D\mathsf P|^2}\)
\]
with $\Gamma(m,p)$ given by~\eqref{Gamma(m,p)}. Finally, we read from the discriminant condition
\[
\mathsf B^2-\mathsf C=\mathsf A^2\(\mathsf b^2-\mathsf a\,\mathsf c\)\le0
\]
that~\eqref{Ultra:coercivity} holds if $m_-(n,p)\le m\le m_+(n,p)$. This concludes the proof.\end{proof}
\subsection{The standard case of the sphere}

As a final check, we observe that the computation in cylindrical coordinates of Section~\ref{Sec:Gamma2} provides us with a proof by induction on the dimension of the \emph{carr\'e du champ} computation: we recover the result on the $(d+1)$-dimensional sphere $\S^{d+1}$ deduced from Section~\ref{Sec:Gamma2} in spherical coordinates by applying the computation of Section~\ref{Sec:adapted} in spherical coordinates, with $n=d+1$ and $\alpha=1$, assuming the result on the $d$-dimensional sphere $\S^d$.

Let us work on $\S^{d+1}$ with cylindrical coordinates $(z,\omega)\in[-1,1]\times\S^d$ and take $\alpha=1$, $n=d+1$. Then $\DD$ is the full gradient on $\S^{d+1}$,
\[
\DD\mathsf P=\big(\sqrt{1-z^2}\,\mathsf P',\tfrac1{\sqrt{1-z^2}}\nabla\mathsf P\big)=\nabla_{\S^{d+1}}\mathsf P\,,
\]
and, since $\mathcal L_{d+1}\mathsf P=(1-z^2)\,\mathsf P''-(d+1)\,z\,\mathsf P'$,
\[
\LLL\mathsf P=\mathcal L_{d+1}\mathsf P+\frac{\Delta\mathsf P}{1-z^2}=\Delta_{\S^{d+1}}\mathsf P\,.
\]
Moreover $d\sigma_{d+1}=d\sigma$ is the uniform probability measure on $\S^{d+1}$, because $Z_{d+1}=|\S^d|\,B\big(\tfrac12,\tfrac{d+1}2\big)=|\S^{d+1}|$.
\begin{proposition}\label{Prop:standard} On $\S^{d+1}$, with $n=d+1$, $\alpha=1$ and the critical choice $m=q=\frac{p+2}{2\,p}$ with $p=2^\star=\frac{2\,(d+1)}{d-1}$, the following holds.
\begin{enumerate}
\item[\rm(i)] The operator~\eqref{KPsub} coincides with the operator $\mathsf K_{d+1}$ of Section~\ref{Sec:Pressure} written on $\S^{d+1}$:
\[
\mathbf K[\mathsf P]=\mathsf K_{d+1}[\mathsf P]=\frac12\,\Delta_{\S^{d+1}}\big(|\nabla\mathsf P|^2\big)-\nabla\mathsf P\cdot\nabla\Delta_{\S^{d+1}}\mathsf P-\frac1{d+1}\,\big(\Delta_{\S^{d+1}}\mathsf P\big)^2\,.
\]
Hence Lemma~\ref{Lem:Ksub} on $\S^{d+1}$ is the same as Lemma~\ref{Lem:KSd} on $\S^{d+1}$ at the critical exponent.
\item[\rm(ii)] Corollary~\ref{Cor:Ksub} reduces to the monotonicity estimate of Proposition~\ref{Prop:ExpDecayFisher1} on $\S^n$, \emph{i.e.},
\be{Sn}
-\,\frac12\,m\,p^2\,\frac d{dt}\(\nrmSn{\DD u}2^2+\frac\lambda{p-2}\,\nrmSn u2^2\)\ge(d+1-\lambda)\,\isn{v^m\,|\nabla_{\S^{d+1}}\mathsf P|^2}\,.
\ee
\end{enumerate}
\end{proposition}
\begin{proof} We have $\Gamma(m,p)=0$, $m-\frac1p=\frac12$, $2\,(\frac1p+1-m)=1$, $q=m$ and $1-m=\frac{p-2}{2\,p}=\frac1n=\frac1{d+1}$,and by~\eqref{KPsub}
\[
\mathbf K[\mathsf P]=\frac12\,\LLL\(|\DD\mathsf P|^2\)-\DD\mathsf P\cdot\DD(\LLL\mathsf P)-\frac1{d+1}\,(\LLL\mathsf P)^2=\mathsf K_{d+1}[\mathsf P]\,,
\]
while in the definition~\eqref{Kd} of $\mathsf K_{d+1}$ the term involving $|\nabla\mathsf P|^4/\mathsf P^2$ vanishes because $q=m$, and $q-1-m=-1$, $q+1-m=1$, $1-m=1/(d+1)$, which proves (i).

Apply Proposition~\ref{Prop:Ksub} with $n=d+1$, $\alpha=1$, $m=q=d/(d+1)$ and notice that
\[
\tfrac12\,\Delta_{\S^d}(|\nabla\mathsf P|^2)-\nabla\mathsf P\cdot\nabla\Delta_{\S^d}\mathsf P-\tfrac1d\,(\Delta_{\S^d}\mathsf P)^2-(d-1)\,|\nabla\mathsf P|^2=\mathsf K_d[\mathsf P]-(d-1)\,|\nabla\mathsf P|^2=\|\mathrm L\mathsf P\|^2\,.
\]
For (ii), apply Corollary~\ref{Cor:zeta} with $d$ replaced by $d+1$ at $n=d+1$: the constant is $(n-\,d/(n-1)=d-1=(n-2)\,\alpha^2$, because $\alpha_{\rm FS}^2=d/(n-1)=1$. Hence in Corollary~\ref{Cor:Ksub} the coefficient of the last term is $(n-2)(\alpha_{\rm FS}^2-\alpha^2)=0$, while $\alpha^2(n-1)/q=n\,\alpha^2=d+1$, so that~\eqref{Sn} is precisely the estimate of Proposition~\ref{Prop:ExpDecayFisher1} on $\S^{d+1}$ with $\gamma(m,p)=0$.\end{proof}

\begin{funding} This work has been partially supported by the Project CONVIVIALITY (ANR-23-CE40-0003) of the French National Research Agency. E.B.D.~received funding from the European Union's Horizon 2020 research and innovation programme under the Marie Sk{\l}odowska-Curie grant agreement n\textsuperscript{o}101034255. \\[2mm]
\noindent{\small\copyright\,\the\year\ by the authors. This paper may be reproduced, in its entirety, for non-commercial purposes. \href{https://creativecommons.org/licenses/by/4.0/legalcode}{CC-BY 4.0}}
\end{funding}


\begin{thebibliography}{10}

\bibitem{MR2375056}
{\sc A.~Arnold, J.-P. Bartier, and J.~Dolbeault}, {\em Interpolation between
  logarithmic {S}obolev and {P}oincar\'e{} inequalities}, Commun. Math. Sci., 5
  (2007), pp.~971--979.

\bibitem{MR2152502}
{\sc A.~Arnold and J.~Dolbeault}, {\em Refined convex {S}obolev inequalities},
  J. Funct. Anal., 225 (2005), pp.~337--351.

\bibitem{MR1230930}
{\sc W.~Beckner}, {\em Sharp {S}obolev inequalities on the sphere and the
  {M}oser-{T}rudinger inequality}, Ann. of Math. (2), 138 (1993), pp.~213--242.

\bibitem{1991}
{\sc M.-F. Bidaut-V\'eron and L.~V\'eron}, {\em Nonlinear elliptic equations on
  compact {R}iemannian manifolds and asymptotics of {E}mden equations}, Invent.
  Math., 106 (1991), pp.~489--539.

\bibitem{SBI}
{\sc E.~Bou~Dagher and J.~Dolbeault}, {\em Interpolation inequalities on the
  sphere and phase transition: rigidity, symmetry and symmetry breaking},
  Preprint arXiv \href{https://arxiv.org/abs/2210.16878 }{2210.16878 },
  (2024), pp.~1--26.

\bibitem{MR2381156}
{\sc J.~Demange}, {\em Improved {G}agliardo-{N}irenberg-{S}obolev inequalities
  on manifolds with positive curvature}, J. Funct. Anal., 254 (2008),
  pp.~593--611.

\bibitem{Dolbeault_2020b}
{\sc J.~Dolbeault and M.~J. Esteban}, {\em Improved interpolation inequalities
  and stability}, Advanced Nonlinear Studies, 20 (2020), pp.~277--291.

\bibitem{MR3177759}
{\sc J.~Dolbeault, M.~J. Esteban, M.~Kowalczyk, and M.~Loss}, {\em Improved
  interpolation inequalities on the sphere}, Discrete Contin. Dyn. Syst. Ser.
  S, 7 (2014), pp.~695--724.

\bibitem{DEKL2014}
{\sc J.~Dolbeault, M.~J. Esteban, M.~Kowalczyk, and M.~Loss}, {\em Improved
  interpolation inequalities on the sphere}, Discrete and Continuous Dynamical
  Systems Series S (DCDS-S), 7 (2014), pp.~695--724.

\bibitem{MR3229793}
{\sc J.~Dolbeault, M.~J. Esteban, and M.~Loss}, {\em Nonlinear flows and
  rigidity results on compact manifolds}, J. Funct. Anal., 267 (2014),
  pp.~1338--1363.

\bibitem{MR3570296}
\leavevmode\vrule height 2pt depth -1.6pt width 23pt, {\em Rigidity versus
  symmetry breaking via nonlinear flows on cylinders and {E}uclidean spaces},
  Invent. Math., 206 (2016), pp.~397--440.

\bibitem{MR3640894}
\leavevmode\vrule height 2pt depth -1.6pt width 23pt, {\em Interpolation
  inequalities on the sphere: linear vs. nonlinear flows}, Ann. Fac. Sci.
  Toulouse Math. (6), 26 (2017), pp.~351--379.

\bibitem{MR4548855}
{\sc J.~Dolbeault and A.~Zhang}, {\em Parabolic methods for ultraspherical
  interpolation inequalities}, Discrete Contin. Dyn. Syst., 43 (2023),
  pp.~1347--1365.

\bibitem{MR1973285}
{\sc V.~Felli and M.~Schneider}, {\em Perturbation results of critical elliptic
  equations of {C}affarelli-{K}ohn-{N}irenberg type}, J. Differential
  Equations, 191 (2003), pp.~121--142.

\bibitem{MR1796718}
{\sc R.~Lata{\l}a and K.~Oleszkiewicz}, {\em Between {S}obolev and
  {P}oincar\'e}, in Geometric aspects of functional analysis, vol.~1745 of
  Lecture Notes in Math., Springer, Berlin, 2000, pp.~147--168.

\bibitem{MR1132767}
{\sc J.~M. Pearson}, {\em Best constants in {S}obolev inequalities for
  ultraspherical polynomials}, Arch. Rational Mech. Anal., 116 (1992),
  pp.~361--374.

\end{thebibliography}
\end{document}